\documentclass[11pt]{article}
\usepackage{amsmath,amssymb}
\usepackage{graphicx}
\usepackage{array}

\renewcommand{\arraystretch}{1.22}
\IfFileExists{booktabs.sty}{%
  \usepackage{booktabs}
}{%
  \newcommand{\toprule}{\hline\hline}
  \newcommand{\midrule}{\hline}
  \newcommand{\bottomrule}{\hline\hline}
}

\makeatletter
\def\@begintheorem#1#2{\trivlist \item[\hskip \labelsep{\bfseries #1\ #2.}]\itshape}
\def\@opargbegintheorem#1#2#3{\trivlist \item[\hskip \labelsep{\bfseries #1\ #2}]\ {\bfseries (#3).}\ \itshape\ignorespaces}
\newtheorem{theorem}{Theorem}[section]
\newtheorem{lemma}[theorem]{Lemma}
\newtheorem{proposition}[theorem]{Proposition}

\newtheorem{definition@raw}[theorem]{Definition}
\newtheorem{remark@raw}[theorem]{Remark}
\newtheorem{example@raw}[theorem]{Example}

\newenvironment{remark}[1][]{\if\relax\detokenize{#1}\relax\remark@raw\else\remark@raw[#1]\fi\upshape}{\endremark@raw}

\makeatother
\newenvironment{proof}[1][Proof]{\par\smallskip\noindent\textit{#1.}\ }{\hfill$\square$\par\smallskip}

\newcommand{\C}{\mathbb{C}}
\newcommand{\R}{\mathbb{R}}
\newcommand{\Z}{\mathbb{Z}}
\newcommand{\Q}{\mathbb{Q}}
\newcommand{\RePt}{\operatorname{Re}}
\newcommand{\ImPt}{\operatorname{Im}}
\newcommand{\oc}[2]{#1^{(#2)}}

\newcommand{\Area}{\operatorname{Area}}
\newcommand{\BHD}{B_{\mathrm{HD}}}

\title{\textbf{No Planar $2$-Reptile is a $3$-Reptile}}

\author{Thomas W.\ Colthurst\\
Google\\
\texttt{thomaswc@google.com}}
\date{December 17, 2026}

\begin{document}
\maketitle

\begin{abstract}
A compact subset $K \subset \R^2$ with non-empty interior is called a \emph{$k$-reptile} if it can be tiled by $k$ congruent, essentially disjoint copies of itself scaled by $k^{-1/2}$, where each similarity transformation is allowed either to preserve or to reverse orientation (i.e., reflections are permitted). Answering a longstanding question of Branko Gr\"unbaum (Problem C17 in Croft, Falconer, and Guy, \emph{Unsolved Problems in Geometry}, 1991) and removing the rationality and orientation-preserving hypotheses of Ngai, Sirvent, Veerman, and Wang (\emph{Geometriae Dedicata} 82, 2000), we prove that no planar $2$-reptile is a $3$-reptile.  A Lean~4 formalization of the proof is provided in the supplementary materials.
\end{abstract}

\section{Introduction and Prior Work}

\subsection{Historical Background}

In 1964, Solomon Golomb~\cite{Golomb1964} introduced the concept of a \emph{replicating figure} or \emph{rep-tile}: a compact figure $K \subset \R^D$ with non-empty interior that can be dissected into $k \ge 2$ congruent, non-overlapping pieces, each similar to $K$. In the Euclidean plane $\R^2 \cong \C$, a $k$-reptile $K$ satisfies the set equation
\begin{equation}\label{eq:reptile_set}
  K = \bigcup_{j=1}^k f_j(K), \qquad \Area\bigl(f_i(K) \cap f_j(K)\bigr) = 0 \quad (i \neq j),
\end{equation}
where $\Area$ denotes two-dimensional Lebesgue measure ($\mathrm{Leb}$)
and each $f_j : \C \to \C$ is a planar similarity transformation. Because the $k$ pieces $f_j(K)$ are congruent to one another, they share a common linear contraction ratio $r > 0$. Moreover, since a non-empty open set in $\R^2$ has strictly positive area, the essential disjointness $\Area\bigl(f_i(K) \cap f_j(K)\bigr) = 0$ forces the pieces to have disjoint interiors; additivity of area then gives
$$\Area(K) = \sum_{j=1}^k \Area(f_j(K)) = k r^2 \Area(K),$$
forcing $r = r_k := k^{-1/2}$.
We will find it convenient to work in the complex plane, where
every similarity with contraction ratio $k^{-1/2}$ takes the form
\begin{equation}\label{eq:sim_form}
  f_j(z) = a_j z^{(\epsilon_j)} + b_j, \qquad |a_j|^2 = \frac{1}{k}, \quad b_j \in \C, \quad \epsilon_j \in \{+1, -1\},
\end{equation}
where $z^{(+1)} := z$ if $f_j$ is orientation-preserving (a direct similarity) and $z^{(-1)} := \bar{z}$ if $f_j$ is orientation-reversing (a reflected similarity).

Applying the change-of-variables formula $|\det Df_j| = |a_j|^2 = 1/k$ and the
essential disjointness from~\eqref{eq:reptile_set} directly shows that the
normalized Lebesgue measure $\nu := \Area(K)^{-1}\mathrm{Leb}|_K$ satisfies the invariance identity
\begin{equation}\label{eq:nu_def}
\qquad \int_K \phi(z)\,d\nu(z) = \frac{1}{k}\sum_{j=1}^k \int_K \phi\bigl(f_j(z)\bigr)\,d\nu(z)
\end{equation}
for every continuous function $\phi : \C \to \C$. By Hutchinson's theorem~\cite{BarnsleyDemko1985,Hutchinson1981}, the iterated function system (IFS) $\{f_1, \dots, f_k\}$ in fact uniquely determines both the compact attractor $K$ and the invariant probability measure $\nu$.

Following Bandt~\cite{Bandt1991}, Kenyon~\cite{Kenyon1992}, Gelbrich~\cite{Gelbrich1994}, Vince~\cite{Vince1995}, and Lagarias and Wang~\cite{LagariasWang1996}, planar reptiles lie at the intersection of fractal geometry, algebraic number theory (as radix expansions in imaginary quadratic fields), and crystallographic tiling theory. Notice that iterating~\eqref{eq:reptile_set} $m$ times shows that every $k$-reptile is automatically a $k^m$-reptile for all integers $m \ge 1$. Conversely, a foundational question posed by Branko Gr\"unbaum and featured as Problem~C17 in the monograph \emph{Unsolved Problems in Geometry} by Croft, Falconer, and Guy~\cite{CroftFalconerGuy1991} asks:
\begin{quote}
  \emph{Can a planar figure $K \subset \R^2$ be simultaneously a $2$-reptile and a $3$-reptile?}
\end{quote}

\begin{figure}[p]
\centering
\includegraphics[width=0.96\textwidth]{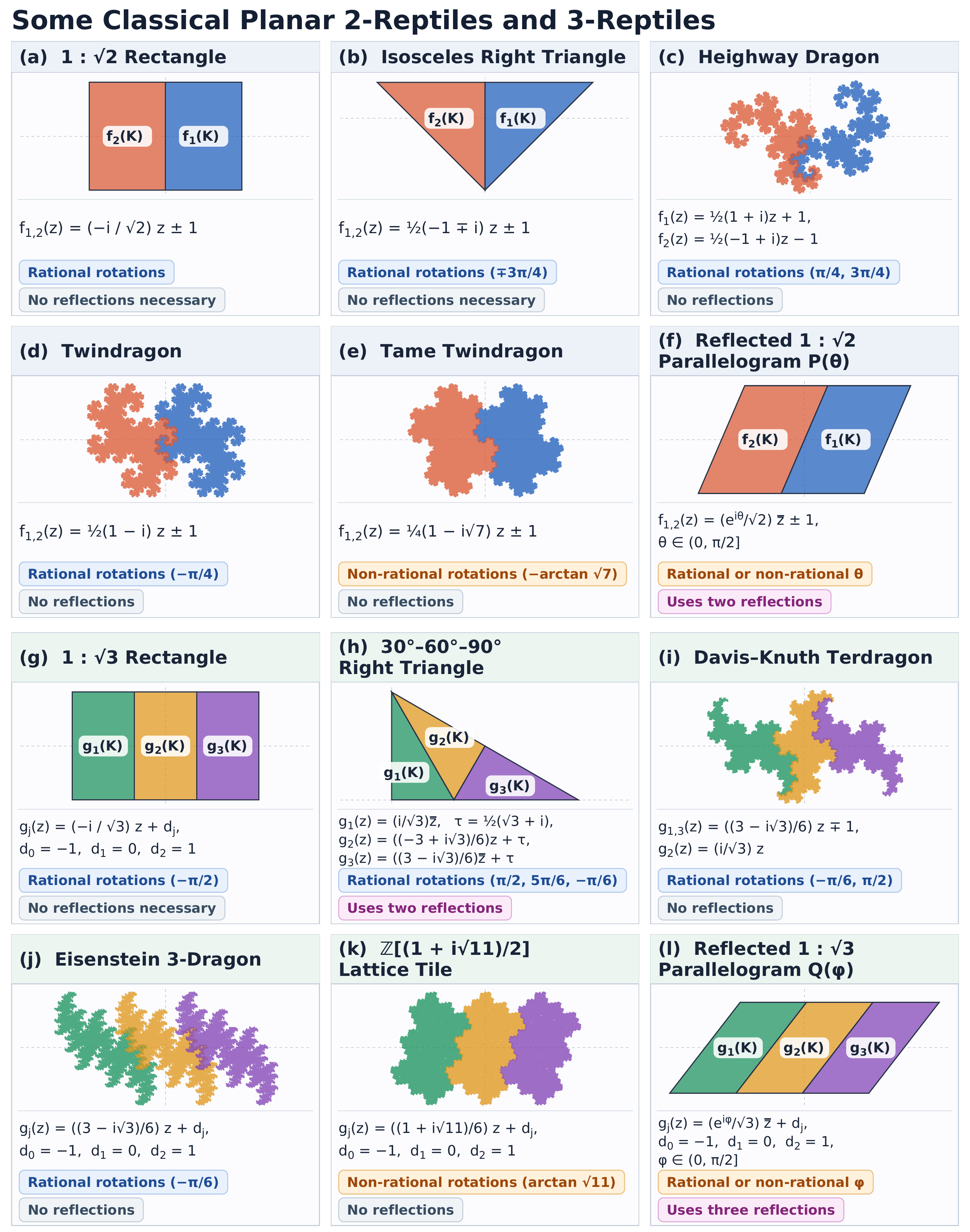}
	\caption{Classical planar $2$-reptiles and $3$-reptiles.}
	\label{fig:classical_reptiles}
\end{figure}

In a 2000 paper, Ngai, Sirvent, Veerman, and Wang~\cite{NgaiSirventVeermanWang2000} studied planar $2$-reptiles under two restrictive assumptions: (i) all similarity transformations $f_j$ are orientation-preserving ($\epsilon_j = +1$), and (ii) the rotation angles of $a_j$ are \emph{rational} multiples of $\pi$ (so that the linear parts generate a finite cyclic rotation group).
Under these hypotheses, which cover many but not all of the classical planar $2$-reptiles in Figure~\ref{fig:classical_reptiles} (see also Scheicher and Thuswaldner~\cite{ScheicherThuswaldner2003} and Akiyama and Loridant~\cite{AkiyamaLoridant2011}),
they proved~\cite[Theorem~1.4]{NgaiSirventVeermanWang2000} that \emph{no rational orientation-preserving $2$-reptile is a rational orientation-preserving $3$-reptile}.

However, boundary and extreme-point arguments that rely on finite rotational orbits break down when rotation angles are allowed to be irrational multiples of $\pi$ or when reflections ($\epsilon_j = -1$) are permitted. Indeed, once reflections are permitted, planar $2$-reptiles and $3$-reptiles are no longer rigid discrete families:
\begin{itemize}
  \item Every parallelogram $P(\theta)$ with side ratio $1:\sqrt{2}$ and acute angle $\theta \in (0, \pi/2]$ is a genuine convex $2$-reptile dissected by its midline into two reflected copies ($\epsilon_1 = \epsilon_2 = -1$; Figure~\ref{fig:classical_reptiles}(f));
  \item Every parallelogram $Q(\phi)$ with side ratio $1:\sqrt{3}$ and acute angle $\phi \in (0, \pi/2]$ is a genuine convex $3$-reptile dissected by its trisection lines into three reflected copies ($\delta_1 = \delta_2 = \delta_3 = -1$; Figure~\ref{fig:classical_reptiles}(l)).
\end{itemize}

\subsection{Our Approach}

Our analysis focuses on the complex moments~\cite{BarnsleyDemko1985}
\begin{equation}\label{eq:complex_moment_def}
  \mu_{p,q} := \int_K z^p \bar{z}^q \, d\nu(z) \qquad (p, q \ge 0).
\end{equation}

These moments have two crucial properties.  First,
by~\eqref{eq:nu_def}, they are determined algebraically as a rational function
of the IFS parameters.  Second, they are determined geometrically purely by
the reptile shape $K$.  Thus, each moment gives us an identity relating the
IFS parameters of the $2$-reptile and $3$-reptiles.  By combining enough
moment equations, we derive a contradiction.

Before counting equations though, we must first do some normalization.
We choose coordinates such that the centroid of $k$ is at the origin:
$\mu_{1,0} = 0$.  We then scale and rotate so that the translations of the
$2$-IFS are $b_1 = 1$ and $b_2 = -1$.
This fixes the degree-$2$ polar moment to be $\mu_{1,1} = 2$.
We are left with a $2$-IFS with $2$ real rotational parameters
and a planar $3$-IFS has $3$ real rotational parameters.
The $3$-IFS has three complex translation parameters $(d_1, d_2, d_3) \in \C^3$,
but our previous normalizations impose the one complex constraint
$d_1 + d_2 + d_3 = 0$ and the one real contraint $|d_1|^2 + |d_2|^2 + |d_3|^2 = 4$,
leaving only $3$ real degrees of freedom.  All told, that gives $8$ parameters
across the two IFSes.

Now consider the moment equations for $\mu_{p,q}$ by total degree ($= p + q$).

\begin{itemize}
  \item At \textbf{degrees $\le 3$}, the remaining moments $(\mu_{2,0}, \mu_{2,1}, \mu_{3,0}) \in \C^3$ impose only $6$ real equations on the $8$ real IFS parameters.
Along the reflected parallelogram families in Section~\ref{sec:close_pairs}, $P(\theta)$ ($1:\sqrt{2}$) and $Q(\phi)$ ($1:\sqrt{3}$) provably share \emph{identical} moments of all degrees $d \le 3$ on the continuous $1$-parameter curve $4\sqrt{5 + 4\cos 2\theta} = 3\sqrt{10 + 6\cos 2\phi}$ (in particular, $P(\theta_0)$ at $\theta_0 = \frac{1}{2}\arccos(-11/16) \approx 66.72^\circ$ matches the $1:\sqrt{3}$ rectangle $Q(90^\circ)$). Across all $12$ canonical reflection classes, numerical optimization achieves squared degree-$3$ residuals $E_3 < 10^{-31}$ (Table~\ref{tab:reflection_classes}).

\item At \textbf{degree $4$}, the moments $(\mu_{2,2}, \mu_{3,1}, \mu_{4,0}) \in \R \times \C^2$ add $5$ new real constraints, bringing the total to $6 + 5 = 11 > 8$. 
The new constraints allow us to derive expressions for
$\kappa_{2,2} := \mu_{2,2} - |\mu_{2,0}|^2$
that rule out several special cases:
\begin{itemize}
\item Equilateral and near-equilateral $3$-reptiles (Theorem~\ref{thm:no_equilateral}),

\item Centrally symmetric $2$-reptiles versus uniform $3$-reptiles (Theorem~\ref{thm:no_symmetric_lattice}),

\item Centrally symmetric $2$-reptiles with $|\mu_{2,0}| < \frac{1}{2} \mu_{1,1}$ in centered coordinates (Theorem~\ref{thm:no_classical_symmetric}).
\end{itemize}
However, $\kappa_{2,2}$ alone does \emph{not} separate general $2$-reptiles from $3$-reptiles, even when no reflections are allowed.  For example, for the
reflection-free Davis--Knuth terdragon (Figure~\ref{fig:classical_reptiles}(i)),
we have $\hat{\kappa}_{2,2} = \frac{10}{7} \approx 1.429$, strictly larger than both the universal symmetric $2$-reptile value $\frac{4}{3}$ and the
Heighway dragon's $\hat{\kappa}_{2,2} = \frac{281}{204} \approx 1.377$.
And the overlapping asymmetric Eisenstein $3$-IFS in Table~\ref{tab:canonical_moments} likewise achieves $\hat{\kappa}_{2,2} = \frac{55454923}{39397156} \approx 1.408$.

In addition to the constraint counting argument, the numerical evidence
strongly suggests that no planar $2$-reptile and $3$-reptile can share
moments up to degree 4.  However, we currently have no proof of that.

\item At \textbf{degrees $\le 6$},
extending the recursion gives $17$ real equations at degree $5$ and $24$ at
degree $6$.
This allows the $3$-IFS constraints to decouple \emph{additively} across the three pieces once the $2$-IFS moments are enclosed on a compact parameter box. Unlike the analytic degree-$4$ bounds above, our proof covering all $12$ canonical reflection classes---including the general asymmetric reflection-free class $(+1,+1) \times (+1,+1,+1)$---is computer-assisted: we partition the two-dimensional $2$-IFS parameter space into $38{,}671$ dyadic boxes across rational Weierstrass stereographic charts, interpolate the quadratic moment enclosures on each box with non-negative degree-$2$ Bernstein basis polynomials~\cite{Bernstein1912,CargoShisha1966,Garloff1986}, and certify strictly positive lower bounds for a box-dependent, real-valued linear combination of the $3$-IFS piece polynomials (weighted by exact integer dual multipliers $g \in \Z^{29}$) using Putinar sum-of-squares (SOS) decompositions~\cite{Lasserre2001,Parrilo2003,Putinar1993} over the single-piece domain $\Omega$. In fact, this proves the stronger result that no linear expectation functional $E$ on real polynomials of degree at most $6$ with $E(1) = 1$ can be simultaneously invariant under a non-degenerate $2$-IFS and a $3$-IFS. The entire proof is verified inside Lean~4's trusted kernel without floating-point arithmetic (Section~\ref{sec:lean}).
\end{itemize}

\section{Reptile Moments}\label{sec:moments}

Let $K \subset \C$ be a planar $k$-reptile satisfying~\eqref{eq:reptile_set} with similarities $f_j(z) = a_j z^{(\epsilon_j)} + b_j$ ($j = 1, \dots, k$), where $\epsilon_j \in \{+1, -1\}$. To treat orientation-preserving and orientation-reversing maps simultaneously without case splitting, we define the \emph{unified orientation conjugation} operator for any real number $\epsilon$ satisfying $\epsilon^2 = 1$:
\begin{equation}\label{eq:oc_def}
  \oc{z}{\epsilon} := \RePt(z) + i\,\epsilon\,\ImPt(z) = \frac{1+\epsilon}{2}\,z + \frac{1-\epsilon}{2}\,\bar{z}.
\end{equation}
When $\epsilon = +1$, $\oc{z}{+1} = z$; when $\epsilon = -1$, $\oc{z}{-1} = \bar{z}$. For all $z, w \in \C$ and any $\epsilon \in \R$ with $\epsilon^2 = 1$, this polynomial operator satisfies:
\begin{equation}\label{eq:oc_props}
  \bigl|\oc{z}{\epsilon}\bigr|^2 = |z|^2, \qquad \oc{(zw)}{\epsilon} = \oc{z}{\epsilon}\oc{w}{\epsilon}, \qquad \oc{\bigl(\oc{z}{\epsilon}\bigr)}{\epsilon} = z, \qquad \int_K \bigl(\oc{z}{\epsilon}\bigr)^p \bigl(\overline{\oc{z}{\epsilon}}\bigr)^q d\nu = \oc{\mu_{p,q}}{\epsilon},
\end{equation}
where the last equality follows from $\mu_{q,p} = \overline{\mu_{p,q}}$.

\begin{proposition}\label{prop:moment_recursion}
Let $\nu$ be the probability measure on $\C$ invariant under $f_j(z) = a_j \oc{z}{\epsilon_j} + b_j$ ($1 \le j \le k$, $k \ge 2$) with $|a_j|^2 = 1/k$ and $\epsilon_j \in \{\pm 1\}$. For every $p, q \ge 0$, the complex moments $\mu_{p,q} = \int z^p \bar{z}^q \, d\nu(z)$ satisfy
\begin{equation}\label{eq:general_recursion}
  k\,\mu_{p,q} = \sum_{j=1}^k \sum_{r=0}^p \sum_{s=0}^q \binom{p}{r}\binom{q}{s} a_j^r \bar{a}_j^s b_j^{p-r} \bar{b}_j^{q-s} \oc{\mu_{r,s}}{\epsilon_j},
\end{equation}
which uniquely determines every $\mu_{p,q}$ as a rational function over $\Q$ of $(\RePt a_j, \ImPt a_j, \RePt b_j, \ImPt b_j)_{j=1}^k$.
\end{proposition}

\begin{proof}
Expanding $\bigl(a_j \oc{z}{\epsilon_j} + b_j\bigr)^p \bigl(\bar{a}_j \overline{\oc{z}{\epsilon_j}} + \bar{b}_j\bigr)^q$ by the binomial theorem and integrating against $d\nu$ using~\eqref{eq:nu_def} and~\eqref{eq:oc_props} yields~\eqref{eq:general_recursion}. Separating the top-degree term $(r, s) = (p, q)$ gives
\begin{equation}\label{eq:top_deg_decoupling}
  \mu_{p,q} - \alpha_{p,q}\mu_{p,q} - \beta_{p,q}\overline{\mu_{p,q}} = \frac{1}{k}\sum_{j=1}^k \sum_{\substack{0 \le r \le p,\, 0 \le s \le q \\ r+s < p+q}} \binom{p}{r}\binom{q}{s} a_j^r \bar{a}_j^s b_j^{p-r} \bar{b}_j^{q-s} \oc{\mu_{r,s}}{\epsilon_j},
\end{equation}
where $\alpha_{p,q} = \frac{1}{k}\sum_{\epsilon_j = +1} a_j^p \bar{a}_j^q$ and $\beta_{p,q} = \frac{1}{k}\sum_{\epsilon_j = -1} a_j^p \bar{a}_j^q$. Since $|a_j| = k^{-1/2}$, the triangle inequality gives $|\alpha_{p,q}| + |\beta_{p,q}| \le \frac{1}{k}\sum_{j=1}^k |a_j|^{p+q} = k^{-(p+q)/2} \le k^{-1/2} < 1$ for $k \ge 2$ and $p + q \ge 1$. When $p = q$,~\eqref{eq:top_deg_decoupling} is a $1 \times 1$ real equation with positive coefficient $1 - \alpha_{p,p} - \beta_{p,p} > 0$; when $p \neq q$, pairing~\eqref{eq:top_deg_decoupling} with its conjugate gives a $2 \times 2$ linear system for $(\mu_{p,q}, \overline{\mu_{p,q}})$ with real determinant $|1 - \alpha_{p,q}|^2 - |\beta_{p,q}|^2 \ge (1 - |\alpha_{p,q}|)^2 - |\beta_{p,q}|^2 > 0$. Induction on $p + q$ from $\mu_{0,0} = 1$ expresses every $\mu_{p,q}$ as a rational function over $\Q$ of the real and imaginary parts of $a_j, b_j$.
\end{proof}

\begin{remark}[Cartesian Moments $M_{n,m}$ vs.\ Complex Moments $\mu_{p,q}$]
The real Cartesian moments $M_{n,m} := \int_K x^n y^m \, d\nu$ and the complex moments $\mu_{p,q} = \int_K (x+iy)^p (x-iy)^q \, d\nu$ are related by a block-diagonal (degree-preserving) invertible linear transformation at each degree $d = n+m = p+q$:
\begin{align*}
  \mu_{1,0} &= M_{1,0} + i M_{0,1}, &
  \mu_{1,1} &= M_{2,0} + M_{0,2}, \\
  \mu_{2,0} &= (M_{2,0} - M_{0,2}) + 2i M_{1,1}, &
  \mu_{2,1} &= (M_{3,0} + M_{1,2}) + i(M_{2,1} + M_{0,3}), \\
  \mu_{3,0} &= (M_{3,0} - 3M_{1,2}) + i(3M_{2,1} - M_{0,3}), &
  \mu_{2,2} &= M_{4,0} + 2M_{2,2} + M_{0,4}, \\
  \mu_{3,1} &= (M_{4,0} - M_{0,4}) + 2i(M_{3,1} + M_{1,3}), &
  \mu_{4,0} &= (M_{4,0} - 6M_{2,2} + M_{0,4}) + 4i(M_{3,1} - M_{1,3}).
\end{align*}
Whereas the real action of $O(2)$ mixes all $d+1$ Cartesian moments $M_{n,m}$ at degree $d$, the complex moments $\mu_{p,q}$ diagonalize $SO(2)$ into characters $e^{i(p-q)\theta}$ and pair $O(2) \setminus SO(2)$ into $(p,q) \leftrightarrow (q,p)$.
\end{remark}

\begin{lemma}\label{lem:polar_moment}
Let $\nu$ be the probability measure on $\C$ invariant under $f_j(z) = a_j \oc{z}{\epsilon_j} + b_j$ ($1 \le j \le k$, $k \ge 2$) with $|a_j|^2 = 1/k$ and $\epsilon_j \in \{\pm 1\}$. If $\mu_{1,0} = \int z\,d\nu = 0$, then $\mu_{1,1} = \int |z|^2\,d\nu$ satisfies
\begin{equation}\label{eq:polar_identity}
  \sum_{j=1}^k b_j = 0, \qquad (k - 1)\mu_{1,1} = \sum_{j=1}^k |b_j|^2.
\end{equation}
\end{lemma}

\begin{proof}
Setting $(p,q) = (1,0)$ in~\eqref{eq:general_recursion} with $\mu_{1,0} = 0$ gives $0 = \sum_{j=1}^k b_j$. Setting $(p,q) = (1,1)$ with $\mu_{1,0} = \mu_{0,1} = 0$ kills the cross-terms $a_j \bar{b}_j \oc{\mu_{1,0}}{\epsilon_j}$ and $\bar{a}_j b_j \oc{\mu_{0,1}}{\epsilon_j}$, giving $k\mu_{1,1} = \sum_{j=1}^k (|a_j|^2 \mu_{1,1} + |b_j|^2) = \mu_{1,1} + \sum_{j=1}^k |b_j|^2$, since $|a_j|^2 = 1/k$ (for $k \ge 2$).
\end{proof}

\section{Moments of $2$-Reptiles}\label{sec:two_ifs}

Let $K$ be a centered planar $2$-reptile ($\mu_{1,0} = 0$). By Lemma~\ref{lem:polar_moment}, $b_1 + b_2 = 0$ and $\mu_{1,1} = |b_1|^2 + |b_2|^2 = 2|b_1|^2$. Since $K$ has non-empty interior, it contains a small open disk of strictly positive area, so $\mu_{1,1} = \int_K |z|^2\,d\nu > 0$ and hence $b_1 \neq 0$. Rotating and scaling the coordinate system so that $b_1 = 1$ and $b_2 = -1$ fixes $\mu_{1,1} = 2$. In this $2$-IFS-aligned frame, scale-invariant moments are given by $\hat{\mu}_{p,q} := 2^{-(p+q)/2}\mu_{p,q}$ (so $\hat{\mu}_{1,1} = 1$, with $\hat{\mu}_{2,0}$ generally complex; in Section~\ref{sec:close_pairs} and Table~\ref{tab:canonical_moments} we perform one further rotation aligning the principal inertia axis so that $\hat{\mu}_{2,0} \ge 0$ is real).

Since $b_1 = 1$ and $b_2 = -1$ are real and $|a_1|^2 = |a_2|^2 = 1/2$, we introduce the five reflection-absorbing auxiliary pairs for $i \in \{1, 2\}$:
\begin{equation}\label{eq:aux_2ifs}
  v_i := a_i^2 \oc{\mu_{2,0}}{\epsilon_i}, \quad
  w_i := a_i \oc{\mu_{2,1}}{\epsilon_i}, \quad
  z_i := a_i^3 \oc{\mu_{3,0}}{\epsilon_i}, \quad
  q_i := a_i^2 \oc{\mu_{3,1}}{\epsilon_i}, \quad
  r_i := a_i^4 \oc{\mu_{4,0}}{\epsilon_i}.
\end{equation}
By~\eqref{eq:oc_props} and $|a_i| = 2^{-1/2}$, their moduli are completely independent of the reflection signs $\epsilon_i \in \{\pm 1\}$:
\begin{equation}\label{eq:aux_2ifs_moduli}
  |v_i| = \frac{1}{2}|\mu_{2,0}|, \quad
  |w_i| = \frac{1}{\sqrt{2}}|\mu_{2,1}|, \quad
  |z_i| = \frac{1}{2\sqrt{2}}|\mu_{3,0}|, \quad
  |q_i| = \frac{1}{2}|\mu_{3,1}|, \quad
  |r_i| = \frac{1}{4}|\mu_{4,0}|.
\end{equation}
Because we may reorder the similarities within an IFS (and restore $b_1 = 1, b_2 = -1$ via the $180^\circ$ rotation $z \mapsto -z$ when swapping $f_1$ and $f_2$), we may assume without loss of generality that $(\epsilon_1, \epsilon_2)$ lies in one of three reflection classes: $(+1, +1)$, $(+1, -1)$, or $(-1, -1)$. Evaluating Proposition~\ref{prop:moment_recursion} for $k = 2$, $b_1 = 1$, $b_2 = -1$, $\mu_{0,0} = 1$, $\mu_{1,0} = 0$, and $\mu_{1,1} = 2$---and substituting $v_1 + v_2 = 2(\mu_{2,0} - 1)$ from~\eqref{eq:2ifs_20} into the degree-$4$ expansions---yields the exact degree $2$--$4$ moment system of a general $2$-IFS across all three classes:
\begin{align}
  2\mu_{2,0} &= (v_1 + v_2) + 2, \label{eq:2ifs_20} \\
  2\mu_{2,1} &= \frac{1}{2}(w_1 + w_2) + (v_1 - v_2), \label{eq:2ifs_21} \\
  2\mu_{3,0} &= (z_1 + z_2) + 3(v_1 - v_2), \label{eq:2ifs_30} \\
  \frac{3}{2}\mu_{2,2} &= 6 + 4\RePt(\mu_{2,0}) + 2\RePt(w_1 - w_2), \label{eq:2ifs_22} \\
  2\mu_{3,1} &= \frac{1}{2}(q_1 + q_2) + (z_1 - z_2) + \frac{3}{2}(w_1 - w_2) + 6\mu_{2,0} + 2, \label{eq:2ifs_31} \\
  2\mu_{4,0} &= (r_1 + r_2) + 4(z_1 - z_2) + 12\mu_{2,0} - 10. \label{eq:2ifs_40}
\end{align}

To compare second and fourth moments, define the fourth-order radial moment gap $\kappa_{2,2} := \mu_{2,2} - |\mu_{2,0}|^2$ (for a centered distribution this equals $\operatorname{Var}(|z|^2) + \mu_{1,1}^2 - |\mu_{2,0}|^2$, differing by the constant $2\mu_{1,1}^2$ from the fourth bivariate cumulant $\mu_{2,2} - 2\mu_{1,1}^2 - |\mu_{2,0}|^2$). The next theorem summarizes the moment identities for $2$-IFSs that we use to distinguish them from $3$-reptiles.

\begin{theorem}\label{thm:2ifs_universal}
For any planar $2$-IFS $f_1(z) = a_1 \oc{z}{\epsilon_1} + 1$, $f_2(z) = a_2 \oc{z}{\epsilon_2} - 1$ with $|a_1|^2 = |a_2|^2 = 1/2$ and $\epsilon_1, \epsilon_2 \in \{\pm 1\}$, let $\mu_{p,q}$ denote the moments of its invariant probability measure, $v_i := a_i^2 \oc{\mu_{2,0}}{\epsilon_i}$, and $w_i := a_i \oc{\mu_{2,1}}{\epsilon_i}$. Then:
\begin{enumerate}
  \item At degree~$2$,
    \begin{equation}\label{eq:2ifs_re_mu20}
      8\RePt(\mu_{2,0}) = 3|\mu_{2,0}|^2 + 4 + |v_1 - v_2|^2, \qquad \RePt\bigl((v_1 - v_2)(\overline{\mu_{2,0}} - 1)\bigr) = 0.
    \end{equation}
  \item $\bigl|\mu_{2,0} - \frac{4}{3}\bigr| \le \frac{2}{3}$, and hence $\frac{2}{3} \le |\mu_{2,0}| \le 2$ and $\RePt(\mu_{2,0}) \ge \frac{2}{3}$.
  \item At degree~$4$,
    \begin{equation}\label{eq:2ifs_cumulant}
      \mu_{2,2} - |\mu_{2,0}|^2 = \frac{16}{3} + \frac{1}{3}|v_1 - v_2|^2 + \frac{4}{3}\RePt(w_1 - w_2).
    \end{equation}
    Moreover, $v_1 = v_2 \iff \mu_{2,1} = 0 \iff \mu_{3,0} = 0$, in which case $\mu_{2,2} - |\mu_{2,0}|^2 = \frac{16}{3}$.
\end{enumerate}
\end{theorem}

\begin{proof}
By~\eqref{eq:aux_2ifs_moduli}, $|v_1|^2 = |v_2|^2 = \frac{1}{4}|\mu_{2,0}|^2$. Applying the parallelogram law $|v_1 + v_2|^2 + |v_1 - v_2|^2 = 2(|v_1|^2 + |v_2|^2) = |\mu_{2,0}|^2$ to $v_1 + v_2 = 2(\mu_{2,0} - 1)$ gives $4|\mu_{2,0} - 1|^2 + |v_1 - v_2|^2 = |\mu_{2,0}|^2$, which expands to~\eqref{eq:2ifs_re_mu20}, while $\RePt\bigl((v_1 - v_2)(\overline{v_1 + v_2})\bigr) = |v_1|^2 - |v_2|^2 = 0$ gives the orthogonality relation. Since $|v_1 - v_2|^2 \ge 0$, we obtain $3|\mu_{2,0}|^2 - 8\RePt(\mu_{2,0}) + 4 \le 0$, or $|\mu_{2,0} - 4/3|^2 \le 4/9$, which gives~(2). Substituting $4\RePt(\mu_{2,0}) = \frac{3}{2}|\mu_{2,0}|^2 + 2 + \frac{1}{2}|v_1 - v_2|^2$ into~\eqref{eq:2ifs_22} yields $\frac{3}{2}(\mu_{2,2} - |\mu_{2,0}|^2) = 8 + \frac{1}{2}|v_1 - v_2|^2 + 2\RePt(w_1 - w_2)$, and dividing by $3/2$ gives~\eqref{eq:2ifs_cumulant}. Finally, if $v_1 = v_2$, then~\eqref{eq:2ifs_21} gives $2|\mu_{2,1}| = \frac{1}{2}|w_1 + w_2| \le \frac{1}{\sqrt{2}}|\mu_{2,1}|$, so $\mu_{2,1} = 0$ and $w_1 = w_2 = 0$ (and~\eqref{eq:2ifs_30} similarly gives $2|\mu_{3,0}| = |z_1 + z_2| \le \frac{1}{\sqrt{2}}|\mu_{3,0}|$, so $\mu_{3,0} = 0$); conversely, $\mu_{2,1} = 0$ implies $w_1 = w_2 = 0$ and hence $v_1 - v_2 = 2\mu_{2,1} = 0$, while $\mu_{3,0} = 0$ implies $z_1 = z_2 = 0$ and hence $3(v_1 - v_2) = 2\mu_{3,0} = 0$.
\end{proof}

\section{Moments of $3$-Reptiles}\label{sec:three_ifs}

Now suppose $K$ is also a planar $3$-reptile generated by $g_j(z) = c_j \oc{z}{\delta_j} + d_j$ ($j = 1, 2, 3$) with $|c_j|^2 = 1/3$ and $\delta_j \in \{\pm 1\}$. In the same coordinate system where $\mu_{1,0} = 0$ and $\mu_{1,1} = 2$, Lemma~\ref{lem:polar_moment} gives
\begin{equation}\label{eq:d_constraints}
  d_1 + d_2 + d_3 = 0, \qquad |d_1|^2 + |d_2|^2 + |d_3|^2 = 2\mu_{1,1} = 4.
\end{equation}
Define the fundamental degree-$2$, degree-$3$, and degree-$4$ translation invariants of $(d_1, d_2, d_3)$:
\begin{equation}\label{eq:S2_S3_T_def}
  S_2 := \sum_{j=1}^3 d_j^2, \qquad S_3 := \sum_{j=1}^3 d_j^3, \qquad T := \sum_{j=1}^3 |d_j|^2 d_j, \qquad Q_4 := \sum_{j=1}^3 |d_j|^4.
\end{equation}

\begin{theorem}\label{thm:3ifs_syzygies}
Let $(d_1, d_2, d_3) \in \C^3$ satisfy $d_1 + d_2 + d_3 = 0$ and $|d_1|^2 + |d_2|^2 + |d_3|^2 = 4$, and set $S_2 := \sum_{j=1}^3 d_j^2$, $S_3 := \sum_{j=1}^3 d_j^3$, and $T := \sum_{j=1}^3 |d_j|^2 d_j$. Then $|S_2| \le 4$, and:
\begin{enumerate}
  \item The quartic sums satisfy
    \begin{equation}\label{eq:quartic_sums}
      \sum_{j=1}^3 |d_j|^2 d_j^2 = 2 S_2, \qquad \sum_{j=1}^3 d_j^4 = \frac{1}{2} S_2^2, \qquad \sum_{j=1}^3 |d_j|^4 = \frac{16}{3} + \frac{1}{6}|S_2|^2.
    \end{equation}
  \item For each $j \in \{1, 2, 3\}$,
    \begin{equation}\label{eq:magic_pointwise}
      4|d_j|^2 - \RePt\bigl(\overline{S_2}\,d_j^2\bigr) = \frac{16 - |S_2|^2}{3}.
    \end{equation}
  \item For each $j \in \{1, 2, 3\}$,
    \begin{equation}\label{eq:pointwise_d2}
      4 d_j^2 - S_2 |d_j|^2 = S_3 \bar{d}_j - T d_j, \qquad
      4 |d_j|^2 - \overline{S_2}\,d_j^2 = \frac{16 - |S_2|^2}{3} + \bar{T} d_j - T \bar{d}_j.
    \end{equation}
  \item The invariants $(S_2, S_3, T)$ satisfy
    \begin{align}
      3|S_3|^2 - 3|T|^2 &= 4\bigl(16 - |S_2|^2\bigr), \label{eq:real_syzygy} \\
      6\bigl(\overline{S_2}\,S_3^2 + S_2 T^2\bigr) - 48 S_3 T + \bigl(16 - |S_2|^2\bigr) S_2^2 &= 0. \label{eq:complex_syzygy}
    \end{align}
\end{enumerate}
\end{theorem}

\begin{proof}
Since $d_1 + d_2 + d_3 = 0$, the discrete Fourier transform on $\Z/3\Z$ writes $d_j = A\omega^j + B\omega^{-j}$ ($j = 1, 2, 3$) where $\omega = e^{2\pi i/3}$ (with $\omega^{\pm 2} = \omega^{\mp 1}$) and $A, B \in \C$. By Parseval's identity, $\sum_{j=1}^3 |d_j|^2 = 3(|A|^2 + |B|^2) = 4$, so $|A|^2 + |B|^2 = 4/3$. Direct expansion of the Fourier modes using $1 + \omega + \omega^2 = 0$ yields
\[
  S_2 = 6AB, \qquad S_3 = 3(A^3 + B^3), \qquad T = 3(A^2\bar{B} + \bar{A}B^2),
\]
so $|S_2| = 6|A||B| \le 3(|A|^2 + |B|^2) = 4$ by AM--GM, and $|d_j|^2 = \frac{4}{3} + \bar{A}B\omega^j + A\bar{B}\omega^{-j}$, $d_j^2 = \frac{1}{3}S_2 + B^2\omega^j + A^2\omega^{-j}$. The identities~\eqref{eq:quartic_sums}--\eqref{eq:complex_syzygy} follow immediately by comparing coefficients of $1, \omega^j, \omega^{-j}$; moreover, replacing $4$ by $N := \sum_{j=1}^3 |d_j|^2$ makes every equation in Theorem~\ref{thm:3ifs_syzygies} a homogeneous polynomial identity in $(\RePt d_1, \ImPt d_1, \RePt d_2, \ImPt d_2)$ where $d_3 = -d_1 - d_2$, which we verify directly by ring normalization in Lean~4.
\end{proof}

Now set $u_j := c_j^2 \oc{\mu_{2,0}}{\delta_j}$ for $j = 1, 2, 3$, so that $|u_1| = |u_2| = |u_3| = \frac{1}{3}|\mu_{2,0}|$ across all reflection types $\delta_j \in \{\pm 1\}$. Evaluating Proposition~\ref{prop:moment_recursion} with $\mu_{1,0} = 0$, $\mu_{1,1} = 2$, and the quartic reductions~\eqref{eq:quartic_sums} (note in particular that in the $(2,2)$ equation the constant term $\frac{4}{3}\mu_{1,1}\sum|d_j|^2 + Q_4 = \frac{32}{3} + \frac{16}{3} + \frac{1}{6}|S_2|^2 = 16 + \frac{1}{6}|S_2|^2$ has been moved to the right-hand side) yields the degree $2$--$4$ moment equations of the $3$-IFS:
\begin{align}
  \sum_{j=1}^3 u_j &= 3\mu_{2,0} - S_2 =: U_0, \label{eq:3ifs_20} \\
  \sum_{j=1}^3 u_j \bar{d}_j &= 3\mu_{2,1} - T - \frac{1}{3}\sum_{j=1}^3 c_j \oc{\mu_{2,1}}{\delta_j} =: U_{\bar{d}}, \label{eq:3ifs_21} \\
  \sum_{j=1}^3 u_j d_j &= \mu_{3,0} - \frac{1}{3}S_3 - \frac{1}{3}\sum_{j=1}^3 c_j^3 \oc{\mu_{3,0}}{\delta_j} =: U_d, \label{eq:3ifs_30} \\
  2\RePt\sum_{j=1}^3 u_j \bar{d}_j^2 &= \frac{8}{3}\mu_{2,2} - 16 - \frac{1}{6}|S_2|^2 - \mathrm{rem}_{2,2}, \label{eq:3ifs_22} \\
  3\sum_{j=1}^3 u_j |d_j|^2 &= 3\mu_{3,1} - 4S_2 - \mathrm{rem}_{3,1}, \label{eq:3ifs_31} \\
  6\sum_{j=1}^3 u_j d_j^2 &= 3\mu_{4,0} - \frac{1}{2}S_2^2 - \mathrm{rem}_{4,0}, \label{eq:3ifs_40}
\end{align}
where the remainder sums are additive over $j \in \{1, 2, 3\}$:
\begin{align*}
  \mathrm{rem}_{2,2} &= \frac{4}{3}\RePt\sum_{j=1}^3 c_j \bar{d}_j \oc{\mu_{2,1}}{\delta_j}, \\
  \mathrm{rem}_{3,1} &= \sum_{j=1}^3 \Bigl(c_j d_j \oc{\mu_{2,1}}{\delta_j} + c_j^3 \bar{d}_j \oc{\mu_{3,0}}{\delta_j} + \frac{1}{3}c_j^2 \oc{\mu_{3,1}}{\delta_j}\Bigr), \\
  \mathrm{rem}_{4,0} &= \sum_{j=1}^3 \Bigl(4c_j^3 d_j \oc{\mu_{3,0}}{\delta_j} + c_j^4 \oc{\mu_{4,0}}{\delta_j}\Bigr).
\end{align*}

\begin{theorem}\label{thm:3ifs_elimination}
For any planar $3$-IFS $g_j(z) = c_j \oc{z}{\delta_j} + d_j$ ($j = 1, 2, 3$) with $|c_j|^2 = 1/3$ and $\delta_j \in \{\pm 1\}$ whose invariant probability measure has moments $\mu_{p,q}$ satisfying $\mu_{1,0} = 0$ and $\mu_{1,1} = 2$, let $S_2 := \sum_{j=1}^3 d_j^2$ and $u_j := c_j^2 \oc{\mu_{2,0}}{\delta_j}$. Then:
\begin{enumerate}
  \item For any $w_1, w_2, w_3 \in \C$,
    \begin{equation}\label{eq:magic_cancellation}
      8\sum_{j=1}^3 w_j |d_j|^2 - \overline{S_2}\sum_{j=1}^3 w_j d_j^2 - S_2 \sum_{j=1}^3 w_j \bar{d}_j^2 = \frac{2(16 - |S_2|^2)}{3}\sum_{j=1}^3 w_j.
    \end{equation}
  \item For $\bar{u} := \mu_{2,0} - \frac{1}{3}S_2$ and $V := 3\sum_{j=1}^3 |u_j - \bar{u}|^2 \ge 0$,
    \begin{equation}\label{eq:3ifs_variance}
      V = |\mu_{2,0}|^2 - |3\mu_{2,0} - S_2|^2 \ge 0, \quad 6\RePt(\overline{S_2}\mu_{2,0}) = 8|\mu_{2,0}|^2 + |S_2|^2 + V, \quad 2|\mu_{2,0}| \le |S_2| \le 4|\mu_{2,0}|.
    \end{equation}
  \item Let $U_d := \sum_{j=1}^3 u_j d_j$, $U_{\bar{d}} := \sum_{j=1}^3 u_j \bar{d}_j$, $V_{d^2} := \sum_{j=1}^3 u_j(d_j^2 - \frac{1}{3}S_2)$, $V_{|d|^2} := \sum_{j=1}^3 u_j(|d_j|^2 - \frac{4}{3})$, and $V_{\bar{d}^2} := \sum_{j=1}^3 u_j(\bar{d}_j^2 - \frac{1}{3}\overline{S_2})$. Then
    \begin{align}
      (16 - |S_2|^2)\bigl(|\mu_{2,0}|^2 - |3\mu_{2,0} - S_2|^2\bigr) &= 12\bigl(|U_d|^2 + |U_{\bar{d}}|^2\bigr) - 6\RePt\bigl(S_2 \overline{U_d} U_{\bar{d}}\bigr), \label{eq:deg3_parseval} \\
      |S_2|^2 (16 - |S_2|^2)\bigl(|\mu_{2,0}|^2 - |3\mu_{2,0} - S_2|^2\bigr) &= 18\bigl|4V_{|d|^2} - \overline{S_2}V_{d^2}\bigr|^2 + 18(16 - |S_2|^2)|V_{|d|^2}|^2. \label{eq:deg4_parseval}
    \end{align}
  \item With $\mathrm{rem}_{2,2} := \frac{4}{3}\RePt\sum_{j=1}^3 c_j \bar{d}_j \oc{\mu_{2,1}}{\delta_j}$,
    \begin{equation}\label{eq:3ifs_cumulant}
      \mu_{2,2} - |\mu_{2,0}|^2 = 6 - \frac{1}{16}|S_2|^2 + \frac{1}{8}\bigl(|\mu_{2,0}|^2 - |3\mu_{2,0} - S_2|^2\bigr) + \frac{3}{4}\RePt(V_{\bar{d}^2}) + \frac{3}{8}\mathrm{rem}_{2,2}.
    \end{equation}
    If $\mu_{2,1} = \mu_{3,0} = 0$ and either $|S_2| < 4$ or $u_1 = u_2 = u_3$, then
    \begin{equation}\label{eq:3ifs_cumulant_sym}
      \mu_{2,2} - |\mu_{2,0}|^2 = 5 - \frac{1}{48}\bigl(16 - |S_2|^2\bigr) + \frac{1}{8}\bigl(|\mu_{2,0}|^2 - |3\mu_{2,0} - S_2|^2\bigr).
    \end{equation}
\end{enumerate}
\end{theorem}

\begin{proof}
Multiplying~\eqref{eq:magic_pointwise} by $2w_j$ and summing over $j = 1, 2, 3$ yields~\eqref{eq:magic_cancellation}. Since $|u_j|^2 = \frac{1}{9}|\mu_{2,0}|^2$, orthogonal projection of $(u_1, u_2, u_3) \in \C^3$ onto $(1,1,1)$ gives $\sum_{j=1}^3 |u_j - \bar{u}|^2 = \sum_{j=1}^3 |u_j|^2 - \frac{1}{3}|U_0|^2 = \frac{1}{3}(|\mu_{2,0}|^2 - |3\mu_{2,0} - S_2|^2) \ge 0$, which expands to~\eqref{eq:3ifs_variance} and implies $2|\mu_{2,0}| = 3|\mu_{2,0}| - |\mu_{2,0}| \le |S_2| \le 3|\mu_{2,0}| + |\mu_{2,0}| = 4|\mu_{2,0}|$. Let $\hat{u}_\pm := \sum_{j=1}^3 u_j \omega^{\pm j}$, so $|\hat{u}_+|^2 + |\hat{u}_-|^2 = V$. Since $(U_d, U_{\bar{d}})^T = \bigl(\begin{smallmatrix} A & B \\ \bar{B} & \bar{A} \end{smallmatrix}\bigr)(\hat{u}_+, \hat{u}_-)^T$ with determinant $|A|^2 - |B|^2$ satisfying $(|A|^2 - |B|^2)^2 = \frac{1}{9}(16 - |S_2|^2)$, Cramer's rule gives~\eqref{eq:deg3_parseval}, and similarly $(V_{d^2}, V_{|d|^2})^T = \bigl(\begin{smallmatrix} B^2 & A^2 \\ \bar{A}B & A\bar{B} \end{smallmatrix}\bigr)(\hat{u}_+, \hat{u}_-)^T$ gives~\eqref{eq:deg4_parseval}. Substituting $2\RePt\sum u_j \bar{d}_j^2 = \frac{2}{3}\RePt(\overline{S_2}U_0) + 2\RePt(V_{\bar{d}^2})$ and~\eqref{eq:3ifs_variance} into~\eqref{eq:3ifs_22} gives~\eqref{eq:3ifs_cumulant}. Finally, suppose $\mu_{2,1} = \mu_{3,0} = 0$, so $U_d = -\frac{1}{3}S_3$ and $U_{\bar{d}} = -T$. If $u_1 = u_2 = u_3$, then $\hat{u}_+ = \hat{u}_- = 0$, so $U_d = U_{\bar{d}} = 0$, $S_3 = T = 0$, $16 - |S_2|^2 = 0$ by~\eqref{eq:real_syzygy}, and $V_{\bar{d}^2} = 0 = -\frac{1}{9}(16 - |S_2|^2)$. If $|S_2| < 4$, then $\Delta := |A|^2 - |B|^2 \neq 0$ (since $\Delta^2 = \frac{1}{9}(16 - |S_2|^2) > 0$). Using $U_d = -\frac{1}{3}S_3 = -(A^3 + B^3)$ and $U_{\bar{d}} = -T = -3(A^2\bar{B} + \bar{A}B^2)$, Cramer's rule inverts $(U_d, U_{\bar{d}})^T = \bigl(\begin{smallmatrix} A & B \\ \bar{B} & \bar{A} \end{smallmatrix}\bigr)(\hat{u}_+, \hat{u}_-)^T$ to give
\[
  \hat{u}_+ = \frac{(3|B|^2 - |A|^2)A^2 + 2\bar{A}B^3}{\Delta}, \qquad
  \hat{u}_- = \frac{(|B|^2 - 3|A|^2)B^2 - 2A^3\bar{B}}{\Delta}.
\]
Since $\bar{d}_j^2 - \frac{1}{3}\overline{S_2} = \bar{A}^2\omega^j + \bar{B}^2\omega^{-j}$ (by $\omega^{\pm 2} = \omega^{\mp 1}$), we obtain $V_{\bar{d}^2} = \bar{A}^2\hat{u}_+ + \bar{B}^2\hat{u}_-$, so multiplying by $\Delta$ yields
\[
  \Delta\,V_{\bar{d}^2} = |A|^4(3|B|^2 - |A|^2) + |B|^4(|B|^2 - 3|A|^2) + 2\bigl(\bar{A}^3 B^3 - A^3 \bar{B}^3\bigr) = -\Delta^3 - 4i\,\ImPt\bigl(A^3\bar{B}^3\bigr).
\]
Taking the real part cancels the purely imaginary cross term; dividing by $\Delta \neq 0$ gives $\RePt(V_{\bar{d}^2}) = -\Delta^2 = -\frac{1}{9}(16 - |S_2|^2)$ directly, establishing~\eqref{eq:3ifs_cumulant_sym}. (Equivalently, computing $\Delta\,\RePt(\overline{S_2} V_{|d|^2}) = -\frac{2}{3}\Delta\,|T|^2$ and taking the real part of the sum of $u_j$ times the conjugate of the first identity in~\eqref{eq:pointwise_d2} yields $4\RePt(V_{\bar{d}^2}) = \RePt(\overline{S_2}V_{|d|^2}) - \frac{1}{3}|S_3|^2 + |T|^2 = -\frac{1}{3}(|S_3|^2 - |T|^2) = -\frac{4}{9}(16 - |S_2|^2)$.)
\end{proof}

\section{Special Cases}\label{sec:obstruction}

We now combine the $2$-IFS and $3$-IFS moment theories to establish certain
interesting special cases of our main non-existence theorem.

\begin{theorem}\label{thm:no_equilateral}
Let $K \subset \C$ be a centered planar $3$-reptile with piece translations $d_1, d_2, d_3 \in \C$. If $\bigl|d_1^2 + d_2^2 + d_3^2\bigr| < \frac{1}{3}\bigl(|d_1|^2 + |d_2|^2 + |d_3|^2\bigr)$, then $K$ is not a planar $2$-reptile.
\end{theorem}

\begin{proof}
We actually prove the stronger result that no such $3$-IFS can share its degree-$2$ moments with any planar $2$-IFS (allowing arbitrary rotations and reflections in both subdivisions). Suppose $K$ is also a $2$-reptile, and rotate and rescale coordinates so that $b_1 = 1$, $b_2 = -1$, and $\mu_{1,1} = 2$. Then $\sum_{j=1}^3 |d_j|^2 = 4$, so $|S_2| = \bigl|\sum_{j=1}^3 d_j^2\bigr| < \frac{4}{3}$. However, Theorem~\ref{thm:2ifs_universal}(2) gives $|\mu_{2,0}| \ge \frac{2}{3}$ and Theorem~\ref{thm:3ifs_elimination}(2) gives $|S_2| \ge 2|\mu_{2,0}| \ge \frac{4}{3}$, a contradiction.
\end{proof}

In particular, Theorem~\ref{thm:no_equilateral} rules out any planar $3$-reptile whose piece centers form an equilateral triangle ($d_j \propto e^{2\pi i j/3}$, where $d_1^2 + d_2^2 + d_3^2 = 0$).

Call a planar $k$-reptile $K = \bigcup_{j=1}^k f_j(K)$ with similarities $f_j(z) = a_j\oc{z}{\epsilon_j} + b_j$ \emph{uniform} if all $k$ similarities share the same linear part, i.e., $a_1 = \dots = a_k$ and $\epsilon_1 = \dots = \epsilon_k$ (so every contraction factor and orientation sign is the same, and the $k$ pieces are translates of one another; this property is invariant under Euclidean coordinate changes).

\begin{theorem}\label{thm:no_symmetric_lattice}
No centrally symmetric planar $2$-reptile is a uniform planar $3$-reptile.
\end{theorem}

\begin{proof}
We actually prove the stronger result that no centered planar $2$-IFS with vanishing third moments ($\mu_{2,1} = \mu_{3,0} = 0$) can share its moments up to degree~$4$ with any planar $3$-IFS satisfying $u_1 = u_2 = u_3$, where $u_j := c_j^2 \oc{\mu_{2,0}}{\delta_j}$. Indeed, if $K$ is centrally symmetric (meaning $z_0 - (K - z_0) = K$ for some center $z_0$), centering coordinates at $z_0$ sets $-K = K$ and forces every odd-degree moment---in particular $\mu_{1,0} = \mu_{2,1} = \mu_{3,0} = 0$---to vanish; and if $K$ is a uniform $3$-reptile ($c_1 = c_2 = c_3$ and $\delta_1 = \delta_2 = \delta_3$), then $u_1 = u_2 = u_3$ holds automatically (more generally, $c_1^2 = c_2^2 = c_3^2$ and $\delta_1 = \delta_2 = \delta_3$ suffices). Normalize coordinates so that $b_1 = 1$, $b_2 = -1$, and $\mu_{1,1} = 2$. By Theorem~\ref{thm:2ifs_universal}(3), $\mu_{2,2} - |\mu_{2,0}|^2 = \frac{16}{3}$. For the $3$-IFS, $u_1 = u_2 = u_3 =: u$ and $\sum d_j = 0$ imply $U_d = u\sum d_j = 0$ and $U_{\bar{d}} = u\sum \bar{d}_j = 0$. Since $\mu_{2,1} = \mu_{3,0} = 0$, equations~\eqref{eq:3ifs_21}--\eqref{eq:3ifs_30} give $T = -U_{\bar{d}} = 0$ and $S_3 = -3U_d = 0$. The syzygy~\eqref{eq:real_syzygy} then forces $4(16 - |S_2|^2) = 3|S_3|^2 - 3|T|^2 = 0$, so $|S_2|^2 = 16$. Moreover, $u_1 = u_2 = u_3$ implies $V = 3\sum |u_j - \bar{u}|^2 = 0$, so Theorem~\ref{thm:3ifs_elimination}(4) gives $\mu_{2,2} - |\mu_{2,0}|^2 = 5$, contradicting $\frac{16}{3} = 5$.
\end{proof}

\begin{remark}[Universal $\frac{1}{12}$ Canonical Moment Gap]
In particular, Theorem~\ref{thm:no_symmetric_lattice} rules out the $1:\sqrt{2}$ rectangle, the twindragon, the tame twindragon, and the continuous family of reflected $1:\sqrt{2}$ parallelograms $P(\theta)$ ($\theta \in (0, \pi/2]$) against every uniform $3$-reptile (such as panels~(g), (j), (k), and~(l) of Figure~\ref{fig:classical_reptiles}). Moreover, the proof's vanishing third-moment hypothesis $\mu_{2,1} = \mu_{3,0} = 0$ ($v_1 = v_2$) is strictly broader than geometric central symmetry ($-K = K$): in the mixed-reflection class $(\epsilon_1, \epsilon_2) = (+1, -1)$, choosing $a_2^2\overline{\mu_{2,0}} = a_1^2\mu_{2,0}$ yields $\mu_{2,1} = \mu_{3,0} = 0$ with non-zero degree-$5$ moments. Without assuming that a single tile admits both subdivisions, the same calculation in scale-normalized coordinates ($\hat{\mu}_{1,1} = 1$, where $\hat{\mu}_{2,0} = \mu_{2,0}/2$ and $\hat{\mu}_{2,2} = \mu_{2,2}/4$) shows that every planar $2$-reptile with vanishing third moments lies on the parabola $\hat{\mu}_{2,2} - |\hat{\mu}_{2,0}|^2 = \frac{4}{3}$, whereas every uniform (or uniform-$u$) planar $3$-reptile with vanishing third moments lies on the parallel parabola $\hat{\mu}_{2,2} - |\hat{\mu}_{2,0}|^2 = \frac{5}{4}$, separated by the constant vertical gap $\Delta\hat{\kappa}_{2,2} = \frac{4}{3} - \frac{5}{4} = \frac{1}{12}$ (Figure~\ref{fig:moment_space}, Panel~A).
\end{remark}

\begin{theorem}\label{thm:no_classical_symmetric}
Let $K \subset \C$ be a centered planar $2$-reptile with moments $\mu_{2,1} = \mu_{3,0} = 0$ and $|\mu_{2,0}| < \frac{1}{2}\mu_{1,1}$. Then $K$ is not a planar $3$-reptile.
\end{theorem}

\begin{proof}
Normalize coordinates so that $b_1 = 1$, $b_2 = -1$, and $\mu_{1,1} = 2$ (so $\hat{\mu}_{2,0} = \mu_{2,0}/2$ and $|\mu_{2,0}| < 1$). We actually prove the stronger result that no planar $2$-IFS with $\mu_{2,1} = \mu_{3,0} = 0$ can share its moments up to degree $4$ with any planar $3$-IFS having non-collinear translations ($|S_2| < 4$) whenever $|\mu_{2,0}|^2 \le \frac{8}{3}$ ($|\hat{\mu}_{2,0}| \le \sqrt{2/3} \approx 0.8165$), nor with any planar $3$-IFS having collinear translations ($|S_2| = 4$) whenever $|\mu_{2,0}| < 1$ ($|\hat{\mu}_{2,0}| < 1/2$). Indeed, if $|S_2| < 4$, Theorem~\ref{thm:3ifs_elimination}(4) applies, and equating $\mu_{2,2} - |\mu_{2,0}|^2 = \frac{16}{3}$ from~\eqref{eq:2ifs_cumulant} with~\eqref{eq:3ifs_cumulant_sym} gives
\[
  \frac{16}{3} = 5 - \frac{1}{48}\bigl(16 - |S_2|^2\bigr) + \frac{1}{8}\bigl(|\mu_{2,0}|^2 - |3\mu_{2,0} - S_2|^2\bigr).
\]
Multiplying by $48$ and rearranging yields
\[
  6|\mu_{2,0}|^2 = 16 + \bigl(16 - |S_2|^2\bigr) + 6|3\mu_{2,0} - S_2|^2 > 16,
\]
since $16 - |S_2|^2 > 0$ and $|3\mu_{2,0} - S_2|^2 \ge 0$, forcing $|\mu_{2,0}|^2 > \frac{8}{3}$ ($|\hat{\mu}_{2,0}| > \sqrt{2/3}$). On the other hand, if $|S_2| = 4$ (collinear translations on a line $e^{i\psi}\R$ through the origin), Theorem~\ref{thm:3ifs_elimination}(2) gives $4 = |S_2| \le 4|\mu_{2,0}|$, forcing $|\mu_{2,0}| \ge 1$ ($|\hat{\mu}_{2,0}| \ge 1/2$). Both cases contradict $|\mu_{2,0}| < 1$.
\end{proof}

Since any centrally symmetric tile ($-K = K$) has $\mu_{2,1} = \mu_{3,0} = 0$, Theorem~\ref{thm:no_classical_symmetric} rules out all three classical centrally symmetric planar $2$-reptiles---the $1:\sqrt{2}$ rectangle ($|\hat{\mu}_{2,0}| = 1/3$), the tame twindragon ($|\hat{\mu}_{2,0}| = \frac{1}{2\sqrt{2}} \approx 0.3536$), and the twindragon ($|\hat{\mu}_{2,0}| = \frac{1}{\sqrt{5}} \approx 0.4472$; see Table~\ref{tab:canonical_moments})---against arbitrary planar $3$-reptiles.

\begin{table}[t]
\centering
\caption{Numerical upper bounds on the minimum squared complex moment discrepancy $E_d(\epsilon_2, \delta_3) := \min_{\mathbb{T}^2 \times \mathbb{T}^3 \times S^3} F_d$, where $F_d := \sum_{2 \le p+q \le d,\, 0 \le q \le p,\, (p,q) \neq (1,1)} |\mu_{p,q}^{(2)} - \mu_{p,q}^{(3)}|^2$ (fixing $\mu_{1,0} = 0$ and $\mu_{1,1} = 2$), obtained via multi-start L-BFGS-B optimization across all $12$ canonical reflection classes $(\epsilon_2, \delta_3)$ to illustrate the degree-$4$ phase transition. At $d = 3$ ($6$ real equations in $8$ unknowns), optimization achieves residuals $E_3 < 10^{-31}$ in every reflection class (exact degree-$3$ matches are proved analytically along the reflected parallelogram curve in Section~\ref{sec:close_pairs}). At $d \ge 4$ ($11, 17, 24$ real equations in $8$ unknowns for $d = 4, 5, 6$), the system is overdetermined; rigorous proof that no solution exists at $d \le 6$ is given by the exact integer Putinar SOS certificates in the proofs of Theorems~\ref{thm:explicit_example} and~\ref{thm:general_obstruction}.}\label{tab:reflection_classes}
\medskip
\small
\begin{tabular}{@{}llcccc@{}}
\toprule
$2$-IFS $\epsilon_2$ & $3$-IFS $\delta_3$ & $E_3$ ($6$ eqs) & $E_4$ ($11$ eqs) & $E_5$ ($17$ eqs) & $E_6$ ($24$ eqs) \\
\midrule
$(+1, +1)$ [0 refl.] & $(+1, +1, +1)$ [0 refl.] & $< 10^{-31}$ & $9.965 \times 10^{-5}$ & $2.326 \times 10^{-3}$ & $3.736 \times 10^{-2}$ \\
$(+1, +1)$ [0 refl.] & $(+1, +1, -1)$ [1 refl.] & $< 10^{-31}$ & $4.300 \times 10^{-5}$ & $1.160 \times 10^{-3}$ & $1.662 \times 10^{-2}$ \\
$(+1, +1)$ [0 refl.] & $(+1, -1, -1)$ [2 refl.] & $< 10^{-31}$ & $5.271 \times 10^{-5}$ & $2.064 \times 10^{-3}$ & $2.066 \times 10^{-2}$ \\
$(+1, +1)$ [0 refl.] & $(-1, -1, -1)$ [3 refl.] & $< 10^{-31}$ & $1.539 \times 10^{-4}$ & $2.622 \times 10^{-3}$ & $5.937 \times 10^{-2}$ \\
\midrule
$(+1, -1)$ [1 refl.] & $(+1, +1, +1)$ [0 refl.] & $< 10^{-31}$ & $1.244 \times 10^{-4}$ & $2.238 \times 10^{-3}$ & $2.214 \times 10^{-2}$ \\
$(+1, -1)$ [1 refl.] & $(+1, +1, -1)$ [1 refl.] & $< 10^{-31}$ & $3.701 \times 10^{-5}$ & $2.054 \times 10^{-3}$ & $1.430 \times 10^{-2}$ \\
$(+1, -1)$ [1 refl.] & $(+1, -1, -1)$ [2 refl.] & $< 10^{-31}$ & $3.167 \times 10^{-6}$ & $2.143 \times 10^{-3}$ & $1.414 \times 10^{-2}$ \\
$(+1, -1)$ [1 refl.] & $(-1, -1, -1)$ [3 refl.] & $< 10^{-31}$ & $4.178 \times 10^{-5}$ & $2.815 \times 10^{-3}$ & $1.408 \times 10^{-2}$ \\
\midrule
$(-1, -1)$ [2 refl.] & $(+1, +1, +1)$ [0 refl.] & $< 10^{-31}$ & $6.758 \times 10^{-5}$ & $1.607 \times 10^{-3}$ & $8.013 \times 10^{-3}$ \\
$(-1, -1)$ [2 refl.] & $(+1, +1, -1)$ [1 refl.] & $< 10^{-31}$ & $4.516 \times 10^{-5}$ & $6.035 \times 10^{-4}$ & $1.974 \times 10^{-3}$ \\
$(-1, -1)$ [2 refl.] & $(+1, -1, -1)$ [2 refl.] & $< 10^{-31}$ & $4.674 \times 10^{-5}$ & $1.372 \times 10^{-3}$ & $1.310 \times 10^{-2}$ \\
$(-1, -1)$ [2 refl.] & $(-1, -1, -1)$ [3 refl.] & $< 10^{-31}$ & $7.380 \times 10^{-5}$ & $2.128 \times 10^{-3}$ & $1.334 \times 10^{-2}$ \\
\bottomrule
\end{tabular}
\end{table}

Our final special case is actually a preview of the main result.  To prove
that no $2$-reptile is a $3$-reptile, we divide the $2$-IFS's parameter space
into lots of tiny regions.  We then show, for every choice of the $3$-reptile's
refections, there can be no overlap in their moments up to degree 6, considered
as a vector.  

So our final theorem of this section proves that no planar $2$-reptile in one
of those tiny regions can be a orientation-preserving $3$-reptile.  The proof
for other choices of the $3$-reptile's refletions, and for other tiny regions,
is very similar.  But first we need a lemma that describes how we will generate
witnesses to the non-existence of the $3$-reptile:

\begin{lemma}\label{lem:lagrangian_duality}
Suppose the probability measure invariant under a planar $3$-IFS $g_j(z) = c_j \oc{z}{\delta_j} + d_j$ ($j = 1, 2, 3$, $|c_j|^2 = 1/3$, $\delta_j \in \{\pm 1\}$) has complex moments $\mu = (\mu_{p,q})_{0 \le p+q \le 6}$ satisfying $\mu_{0,0} = 1$, $\mu_{1,0} = 0$, and $\mu_{1,1} = 2$. Set $\Omega := \{(c, d) \in \C^2 : |c|^2 = \frac{1}{3},\, |d|^2 \le \frac{8}{3}\}$ and
\[
  \Phi_{p,q,\delta}(c, d; \mu) := \sum_{r=0}^p \sum_{s=0}^q \binom{p}{r}\binom{q}{s} c^r \bar{c}^s d^{p-r} \bar{d}^{q-s} \oc{\mu_{r,s}}{\delta} - \mu_{p,q}.
\]
Then $(c_j, d_j) \in \Omega$ for $j = 1, 2, 3$, and for any $g \in \R^{29}$, the $g$-linear combination $P_\delta(c, d; g, \mu)$ of $\RePt d$, $\ImPt d$, $3|d|^2 - 4$, $\RePt\bigl((|d|^2 - 2)d^2\bigr)$, $\ImPt\bigl((|d|^2 - 2)d^2\bigr)$, $\RePt\Phi_{p,q,\delta}$, $\ImPt\Phi_{p,q,\delta}$ ($2 \le p + q \le 6$, $p > q$), $\RePt\Phi_{2,2,\delta}$, and $\RePt\Phi_{3,3,\delta}$ satisfies $\sum_{j=1}^3 P_{\delta_j}(c_j, d_j; g, \mu) = 0$. In particular, no such $3$-IFS exists if for some $g \in \R^{29}$,
\begin{equation}\label{eq:lagrangian_contradiction}
  \sum_{j=1}^3 \min_{(c_j, d_j) \in \Omega} P_{\delta_j}(c_j, d_j; g, \mu) > 0.
\end{equation}
\end{lemma}

\begin{proof}
By Lemma~\ref{lem:polar_moment}, $\sum_{j=1}^3 d_j = 0$ and $\sum_{j=1}^3 |d_j|^2 = 4$, which by Cauchy--Schwarz implies $|d_j|^2 \le \frac{2}{3}(|d_1|^2 + |d_2|^2 + |d_3|^2) = \frac{8}{3}$, so $(c_j, d_j) \in \Omega$ for $j = 1, 2, 3$. By Theorem~\ref{thm:3ifs_syzygies}(1), $\sum_{j=1}^3 (|d_j|^2 - 2)d_j^2 = 2S_2 - 2S_2 = 0$, and by~\eqref{eq:general_recursion}, $\sum_{j=1}^3 \Phi_{p,q,\delta_j}(c_j, d_j; \mu) = 0$ for every $(p, q)$. Taking the $g$-linear combination gives $\sum_{j=1}^3 P_{\delta_j}(c_j, d_j; g, \mu) = 0$, which contradicts~\eqref{eq:lagrangian_contradiction}.
\end{proof}

\begin{theorem}\label{thm:explicit_example}
No planar $2$-reptile with contractions $f_1(z) = a_1 z + b_1$ and $f_2(z) = a_2 z + b_2$ satisfying
\begin{equation}\label{eq:bhd_angles}
  \arg a_1 \in \Bigl[\frac{\pi}{4},\; \frac{\pi}{4} + 2\arctan\frac{1}{31}\Bigr], \qquad
  \arg a_2 \in \Bigl[\frac{3\pi}{4},\; \frac{3\pi}{4} + 2\arctan\frac{1}{16}\Bigr]
\end{equation}
is an orientation-preserving planar $3$-reptile.
\end{theorem}

\begin{proof}
We actually prove the stronger result that for any $(a_1, a_2) \in \C^2$ with $|a_1|^2 = |a_2|^2 = 1/2$ satisfying~\eqref{eq:bhd_angles} and any $b_1, b_2 \in \C$ such that $f_1(z) = a_1 z + b_1$ and $f_2(z) = a_2 z + b_2$ do not share a fixed point, no linear expectation functional $E$ on real polynomials of degree at most $6$ with $E(1) = 1$ can be simultaneously invariant under $(f_1, f_2)$ and any orientation-preserving planar $3$-IFS $g_j(z) = c_j z + d_j$ ($|c_j|^2 = 1/3$, $j = 1, 2, 3$). Indeed, if $K \subset \C$ were both such a $2$-reptile and an orientation-preserving $3$-reptile, then $0 < \Area(K) < \infty$, normalized Lebesgue measure $\nu = \Area(K)^{-1}\mathrm{Leb}|_K$ would define a linear expectation functional $E(\phi) = \int_K \phi\,d\nu$ satisfying~\eqref{eq:nu_def} for both IFSs, and non-empty interior precludes $f_1$ and $f_2$ from sharing a fixed point $z_0$ (otherwise $\int_K |z - z_0|^2\,d\nu = 0$). Given any such invariant functional $E$, since $|a_1 + a_2| \le \sqrt{2} < 2$, the degree-$1$ recursion $(2 - a_1 - a_2)\mu_{1,0} = b_1 + b_2$ uniquely determines $\mu_{1,0} := E(z)$; translating $z \mapsto z - \mu_{1,0}$ sets the centroid to $0$ and the $2$-IFS translations to $b_1' + b_2' = 0$, with $b_1' \neq 0$ because $f_1$ and $f_2$ do not share a fixed point. Applying the direct similarity $w = (z - \mu_{1,0})/b_1'$ preserves the orientation-preserving multipliers $a_1, a_2$ and $c_1, c_2, c_3$ while normalizing $b_1 = 1$, $b_2 = -1$, and $\mu_{1,0} = 0$. By Proposition~\ref{prop:moment_recursion}, invariance under $(f_1, f_2)$ and $(g_1, g_2, g_3)$ with $E(1) = 1$ forces $E(z^p\bar{z}^q)$ ($p + q \le 6$) to agree with the moments of the invariant probability measures of both IFSs; hence Lemma~\ref{lem:polar_moment} and Lemma~\ref{lem:lagrangian_duality} give $\mu_{1,1} = 2$, $d_1 + d_2 + d_3 = 0$, $\sum_{j=1}^3 |d_j|^2 = 4$, and $(c_j, d_j) \in \Omega$ for $j = 1, 2, 3$.

To turn Lemma~\ref{lem:lagrangian_duality} into an exact, floating-point-free proof, we cover the circle $\{a \in \C : |a|^2 = 1/2\}$ by two rotated rational Weierstrass stereographic charts indexed by $\mathrm{ch} \in \{0, 1\}$:
\begin{equation}\label{eq:weierstrass_chart}
  a^{[\mathrm{ch}]}(t) := (-1)^{\mathrm{ch}}\,\frac{(1 + 2t - t^2) + i(-1 + 2t + t^2)}{2(1 + t^2)} = (-1)^{\mathrm{ch}}\,\frac{1 - i}{2}\,\frac{1 + it}{1 - it}, \qquad t \in [-1, 1],
\end{equation}
which satisfy $\bigl|a^{[\mathrm{ch}]}(t)\bigr|^2 = \frac{1}{2}$ identically over $\Q$: as $t$ increases from $-1$ to $+1$, $a^{[0]}(t) = \frac{1}{\sqrt{2}}e^{i(-\pi/4 + 2\arctan t)}$ sweeps the lower-right semicircle counterclockwise from $\frac{-1-i}{2}$ to $\frac{1+i}{2}$, while $a^{[1]}(t) = \frac{1}{\sqrt{2}}e^{i(3\pi/4 + 2\arctan t)}$ sweeps the complementary upper-left semicircle from $\frac{1+i}{2}$ to $\frac{-1-i}{2}$ (so the four chart pairs $(\mathrm{ch}_1, \mathrm{ch}_2) \in \{0, 1\}^2$ cover the entire $2$-torus $\mathbb{T}^2 = \{(a_1, a_2) : |a_1|^2 = |a_2|^2 = 1/2\}$ over $[-1, 1]^2$, turning every $2$-IFS moment $\mu_{p,q}^{(2)}(t_1, t_2)$ into a rational function over $\Q$). Since $\frac{3\pi}{4} - 2\arctan\frac{15}{16} = \frac{\pi}{4} + 2\arctan\frac{1}{31}$, the angle range~\eqref{eq:bhd_angles} ($\approx [45.00^\circ, 48.70^\circ] \times [135.00^\circ, 142.15^\circ]$) is the image under $(t_1, t_2) \mapsto (a^{[1]}(t_1), a^{[1]}(t_2))$ of the depth-$5$ ($N = 32$) dyadic box
\[
  \BHD := \Bigl[-1,\; -\frac{15}{16}\Bigr] \times \Bigl[0,\; \frac{1}{16}\Bigr],
\]
which contains the Heighway dragon ($a_1 = \frac{1+i}{2}$, $a_2 = \frac{-1+i}{2}$) at $(t_1, t_2) = (-1, 0)$. Parametrizing $\BHD$ with odd integer centers $(M_1, M_2) = (-31, 1)$ by local coordinates $(u_1, u_2) \in [-1, 1]^2$,
\[
  t_1 = \frac{-31 + u_1}{32} \in \Bigl[-1,\; -\frac{15}{16}\Bigr], \qquad
  t_2 = \frac{1 + u_2}{32} \in \Bigl[0,\; \frac{1}{16}\Bigr],
\]
and fixing the integer fixed-point scale $S := 2^{24} = 16{,}777{,}216$, we establish~\eqref{eq:lagrangian_contradiction} uniformly across all $(u_1, u_2) \in [-1, 1]^2$ in four exact integer steps (corresponding to the verifier functions in \texttt{CertDefs.lean}):

\medskip
\noindent\textbf{Step 1: Exact cubic chart enclosures on $\BHD$ (\texttt{computeChartA}).}
Substituting $t = (M + u)/N$ into~\eqref{eq:weierstrass_chart} and clearing $N^2$ writes $a^{[\mathrm{ch}]}((M + u)/N) = \bigl(N_{\mathrm{re}}(u) + i\,N_{\mathrm{im}}(u)\bigr)/D(u)$ over $\Z[u]$, where $D(u) = 2\bigl(N^2 + (M + u)^2\bigr) = 2(N^2 + M^2) + 4Mu + 2u^2 \ge d_{\mathrm{lo}} := 2\bigl(N^2 + \min_{|u|\le 1}(M + u)^2\bigr) > 0$,
\begin{align*}
  N_{\mathrm{re}}(u) &= (-1)^{\mathrm{ch}}\bigl[(N^2 + 2NM - M^2) + (2N - 2M)u - u^2\bigr], \\
  N_{\mathrm{im}}(u) &= (-1)^{\mathrm{ch}}\bigl[(2NM - N^2 + M^2) + (2N + 2M)u + u^2\bigr].
\end{align*}
We approximate $N(u)/D(u)$ modulo $u^4$ by a cubic polynomial $\tilde{a}(u) = \frac{1}{S}(c_0 + c_1 u + c_2 u^2 + c_3 u^3)$ with integer coefficients $c_0, c_1, c_2, c_3 \in \Z$, and form the exact degree-$5$ integer polynomial residual $R(u) := D(u)\bigl(S\tilde{a}(u)\bigr) - S\,N(u) = \sum_{m=0}^5 R_m u^m$. For every $u \in [-1, 1]$, the triangle inequality gives $|R(u)| \le \sum_{m=0}^5 |R_m| =: \|R\|_{\ell_1}$, and dividing by $D(u) \ge d_{\mathrm{lo}}$ certifies
\[
  \bigl|\RePt\bigl(a^{[\mathrm{ch}]}(t) - \tilde{a}(u)\bigr)\bigr| + \bigl|\ImPt\bigl(a^{[\mathrm{ch}]}(t) - \tilde{a}(u)\bigr)\bigr| \;\le\; \frac{\rho_a}{S},
  \qquad \rho_a := \left\lceil \frac{\|R_{\mathrm{re}}\|_{\ell_1} + \|R_{\mathrm{im}}\|_{\ell_1}}{d_{\mathrm{lo}}} \right\rceil,
\]
for $t = (M + u)/N$. On $\BHD$, for the first contraction $(\mathrm{ch}_1, M_1, N) = (1, -31, 32)$, we have $D_1(u_1) = 3970 - 124u_1 + 2u_1^2 \ge d_{\mathrm{lo},1} = 2(32^2 + 30^2) = 3{,}848$, $N_{1,\mathrm{re}}(u_1) = 1921 - 126u_1 + u_1^2$, and $N_{1,\mathrm{im}}(u_1) = 2047 - 2u_1 - u_1^2$ (at $u_1 = -1$, this evaluates to $\frac{2048 + 2048i}{4096} = \frac{1+i}{2}$), with scaled cubic approximations
\begin{align*}
  S\,\tilde{a}_{1,\mathrm{re}}(u_1) &= 8{,}118{,}144 - 278{,}912\,u_1 - 8{,}575\,u_1^2 - 127\,u_1^3, \\
  S\,\tilde{a}_{1,\mathrm{im}}(u_1) &= 8{,}650{,}620 + 261{,}744\,u_1 - 409\,u_1^2 - 145\,u_1^3,
\end{align*}
and exact degree-$5$ remainders
\begin{align*}
  R_{1,\mathrm{re}}(u_1) &= -256 - 1{,}280\,u_1 + 1{,}410\,u_1^2 + 1{,}286\,u_1^3 - 1{,}402\,u_1^4 - 254\,u_1^5 && (\|R_{1,\mathrm{re}}\|_{\ell_1} = 5{,}888), \\
  R_{1,\mathrm{im}}(u_1) &= \phantom{-}248 + 1{,}232\,u_1 - 1{,}530\,u_1^2 - 1{,}446\,u_1^3 + 17{,}162\,u_1^4 - 290\,u_1^5 && (\|R_{1,\mathrm{im}}\|_{\ell_1} = 21{,}908),
\end{align*}
yielding $\rho_{a_1} = \lceil (5{,}888 + 21{,}908) / 3{,}848 \rceil = \lceil 7.2235 \rceil = 8$. For the second contraction $(\mathrm{ch}_2, M_2, N) = (1, 1, 32)$, we have $D_2(u_2) = 2050 + 4u_2 + 2u_2^2 \ge d_{\mathrm{lo},2} = 2(32^2 + 0) = 2{,}048$, $N_{2,\mathrm{re}}(u_2) = -1087 - 62u_2 + u_2^2$, and $N_{2,\mathrm{im}}(u_2) = 959 - 66u_2 - u_2^2$ (giving $\frac{-1024 + 1024i}{2048} = \frac{-1+i}{2}$ at $u_2 = -1$), with scaled cubics
\begin{align*}
  S\,\tilde{a}_{2,\mathrm{re}}(u_2) &= -8{,}896{,}016 - 490{,}050\,u_2 + 17{,}819\,u_2^2 + 443\,u_2^3, \\
  S\,\tilde{a}_{2,\mathrm{im}}(u_2) &= \phantom{-}7{,}848{,}463 - 555{,}459\,u_2 - 14{,}757\,u_2^2 + 571\,u_2^3,
\end{align*}
and exact degree-$5$ remainders
\begin{align*}
  R_{2,\mathrm{re}}(u_2) &= \phantom{-}992 + 828\,u_2 - 498\,u_2^2 - 674\,u_2^3 + 37{,}410\,u_2^4 + \phantom{0{,}}886\,u_2^5 && (\|R_{2,\mathrm{re}}\|_{\ell_1} = 41{,}288), \\
  R_{2,\mathrm{im}}(u_2) &= -994 - 842\,u_2 + 456\,u_2^2 + 604\,u_2^3 - 27{,}230\,u_2^4 + 1{,}142\,u_2^5 && (\|R_{2,\mathrm{im}}\|_{\ell_1} = 31{,}268),
\end{align*}
yielding $\rho_{a_2} = \lceil (41{,}288 + 31{,}268) / 2{,}048 \rceil = \lceil 35.4277 \rceil = 36$.

\medskip
\noindent\textbf{Step 2: Bivariate quadratic moment enclosures on $\BHD$ (\texttt{computeBoxQuadMoments}).}
For any complex integer polynomial $P = P_{\mathrm{re}} + i P_{\mathrm{im}}$, write $\|P\|_{\ell_1} := \|P_{\mathrm{re}}\|_{\ell_1} + \|P_{\mathrm{im}}\|_{\ell_1}$, which bounds $|P(u)|$ on $[-1, 1]$ or $[-1, 1]^2$. From Step~1, $|\RePt(a_k - \tilde{a}_k)| + |\ImPt(a_k - \tilde{a}_k)| \le \rho_{a_k}/S$ implies the Euclidean bound $|S a_k - S\tilde{a}_k(u_k)| \le \rho_{a_k}$. Starting from $W^{(k)}_{0,0} \equiv S$ ($\rho^W_{k,0,0} = 0$), inductively multiplying $W^{(k)}_{\mathrm{prev}}(u_k)$ by $S\tilde{a}_k(u_k)$ or $S\overline{\tilde{a}_k(u_k)}$---rounding coefficients through degree~$3$ after dividing by $S$ to form a cubic integer polynomial $W^{(k)}_{r,s}(u_k)$ and retaining the exact degree-$6$ truncation-and-rounding residual $R^W$ (\texttt{stepW1}, \texttt{buildWTable})---certifies $|S a_k^r \bar{a}_k^s - W^{(k)}_{r,s}(u_k)| \le \rho^W_{k,r,s}$ for all $0 \le r + s \le 6$, where $|a_k| = 2^{-1/2} < 3/4$ gives
\[
  \rho^W_{\mathrm{new}} := \left\lceil \frac{3\,\rho^W_{\mathrm{prev}}}{4} \right\rceil + \left\lceil \frac{\|R^W\|_{\ell_1} + \|W_{\mathrm{prev}}\|_{\ell_1}\,\rho_{a_k}}{S} \right\rceil.
\]

Proceeding by total degree $d = p + q \in \{2, \dots, 6\}$ with $q \le p$ (setting $\tilde{\mu}_{q,p} = \overline{\tilde{\mu}_{p,q}}$ and $\rho^\mu_{q,p} = \rho^\mu_{p,q}$), \texttt{solveMuPair} handles general reflection signs $\epsilon_1, \epsilon_2 \in \{\pm 1\}$ in two stages. First, it constructs a candidate bivariate cubic $X_{p,q}(u_1, u_2) = S\tilde{\mu}_{p,q}(u_1, u_2) \in \Z[u_1, u_2]_{\le 3} + i\Z[u_1, u_2]_{\le 3}$ by solving~\eqref{eq:top_deg_decoupling} modulo total degree~$4$: setting $\tilde{\alpha} = \frac{1}{2}\sum_{\epsilon_k = +1} W^{(k)}_{p,q}/S$, $\tilde{\beta} = \frac{1}{2}\sum_{\epsilon_k = -1} W^{(k)}_{p,q}/S$, and $\tilde{R}$ to the truncated lower-degree right-hand side of~\eqref{eq:top_deg_decoupling}, it performs truncated bivariate power-series division of $\RePt\tilde{R}$ by $1 - \RePt(\tilde{\alpha} + \tilde{\beta})$ when $p = q$, and when $p > q$ it inverts the $2 \times 2$ conjugate system $\tilde{A} X + \tilde{B}\bar{X} = \tilde{R}$ ($\tilde{A} := 1 - \tilde{\alpha}$, $\tilde{B} := -\tilde{\beta}$) via Cramer's rule, dividing $\overline{\tilde{A}}\tilde{R} - \tilde{B}\overline{\tilde{R}}$ by the truncated determinant $\tilde{\Delta} := |\tilde{A}|^2 - |\tilde{B}|^2$ modulo degree~$4$ (requiring positive constant term at $(0, 0)$). Crucially, soundness does not require bounding the error of this truncated $2 \times 2$ determinant inversion: instead, substituting $X_{p,q}$ back into the un-truncated $2$-IFS recursion~\eqref{eq:general_recursion} (at scale $S^2$) yields the exact degree-$6$ integer polynomial residual
\begin{align*}
  \mathcal{R}_{p,q}(u_1, u_2) :=\;& 2 S X_{p,q}(u_1, u_2) \\
  &- \sum_{r=0}^p \sum_{s=0}^q \binom{p}{r}\binom{q}{s}\Bigl[W^{(1)}_{r,s}(u_1)\oc{X_{r,s}}{\epsilon_1}(u_1, u_2) + (-1)^{p-r+q-s} W^{(2)}_{r,s}(u_2)\oc{X_{r,s}}{\epsilon_2}(u_1, u_2)\Bigr].
\end{align*}
Writing $E_{p,q} := S\mu_{p,q}^{(2)} - X_{p,q}$ and $w_{\mathrm{top}} := \frac{1}{2}\bigl(a_1^p\bar{a}_1^q \oc{E_{p,q}}{\epsilon_1} + a_2^p\bar{a}_2^q \oc{E_{p,q}}{\epsilon_2}\bigr)$, subtracting the exact recursion $2 S \mu_{p,q}^{(2)} = \cdots$ from $\mathcal{R}_{p,q}/S$ gives
\[
  |E_{p,q} - w_{\mathrm{top}}| \;\le\; \frac{1}{2}\biggl(\frac{\|\mathcal{R}_{p,q}\|_{\ell_1} + \mathrm{weTot}}{S} + \frac{\mathrm{leTot}}{16}\biggr) \;\le\; \frac{16\,\mathrm{rwScaled} + \mathrm{leTot}}{32},
\]
where $\mathrm{weTot} := \sum_{r \le p,\, s \le q} \binom{p}{r}\binom{q}{s}(\rho^W_{1,r,s} + \rho^W_{2,r,s})\|X_{r,s}\|_{\ell_1}$, $\mathrm{rwScaled} := \lceil (\|\mathcal{R}_{p,q}\|_{\ell_1} + \mathrm{weTot})/S \rceil$, and $\mathrm{leTot} := \sum_{r+s < d} 2\binom{p}{r}\binom{q}{s}\,r_{16}(r+s)\,\rho^\mu_{r,s}$ uses the rational upper bounds $r_{16}(m)/16 \ge 2^{-m/2}$ given by $(r_{16}(0), \dots, r_{16}(6)) = (16, 12, 8, 6, 4, 3, 2)$. Since $|a_k^p\bar{a}_k^q| = 2^{-d/2} \le \alpha_d := r_{16}(d)/16 < 1$ for $2 \le d \le 6$, the parallelogram law yields $|w_{\mathrm{top}}|^2 \le \alpha_d^2 |E_{p,q}|^2$, and the reverse triangle inequality $|E_{p,q}| \le |E_{p,q} - w_{\mathrm{top}}|/(1 - \alpha_d)$ (proved without square roots from $\alpha_d(1 - \alpha_d)|E|^2 \le \alpha_d|E - w|^2 + (1 - \alpha_d)|w|^2$ in \texttt{cvBound\_of\_contract}) certifies $|S\mu_{p,q}^{(2)}(u_1, u_2) - X_{p,q}(u_1, u_2)| \le \rho^\mu_{p,q}$ with
\[
  \rho^\mu_{p,q} := \left\lceil \frac{16\,\mathrm{rwScaled} + \mathrm{leTot}}{2\bigl(16 - r_{16}(p+q)\bigr)} \right\rceil.
\]

Applying Chebyshev degree reduction on $[-1, 1]^2$ (\texttt{poly2ToQuad2})---substituting $u_k^3 = \frac{3}{4}u_k + \frac{1}{4}(4u_k^3 - 3u_k)$ with $|4u_k^3 - 3u_k| \le 1$, and $u_1 u_2^2 = \frac{1}{2}u_1 + \frac{1}{2}u_1(2u_2^2 - 1)$ with $|u_1(2u_2^2 - 1)| \le 1$ (symmetrically for $u_1^2 u_2$), and rounding $q_{10} := \operatorname{round}((3c_{30} + 2c_{12})/4)$ with remainder $\mathrm{rem}_{10} := 3c_{30} + 2c_{12} - 4q_{10}$ (likewise $q_{01}, \mathrm{rem}_{01}$ from $3c_{03} + 2c_{21}$) on each real and imaginary component---compresses each $\tilde{\mu}_{p,q}$ to an integer-scaled bivariate quadratic
\[
  Q_{p,q}(u_1, u_2) = \frac{1}{S}\bigl(c_{00} + c_{10}u_1 + c_{01}u_2 + c_{20}u_1^2 + c_{11}u_1 u_2 + c_{02}u_2^2\bigr)
\]
with per-component reduction error $\rho^{\mathrm{cub}} := \lceil (|c_{30}| + 2|c_{21}| + 2|c_{12}| + |c_{03}| + |\mathrm{rem}_{10}| + |\mathrm{rem}_{01}|)/4 \rceil$ and total integer error radius $\rho^{\mathrm{tot}}_{p,q} := \rho^\mu_{p,q} + \rho^{\mathrm{cub,re}}_{p,q} + \rho^{\mathrm{cub,im}}_{p,q}$ certifying the Euclidean enclosure bound
\begin{equation}\label{eq:quad_enclosure_bound}
  \bigl|\mu_{p,q}^{(2)}(u_1, u_2) - Q_{p,q}(u_1, u_2)\bigr| \;\le\; \frac{\rho^{\mathrm{tot}}_{p,q}}{S} \qquad \forall\,(u_1, u_2) \in [-1, 1]^2.
\end{equation}
For example, on $\BHD$, the integer-scaled quadratic enclosures for $\mu_{2,0}^{(2)}$ and $\mu_{2,2}^{(2)}$ are
\begin{align*}
  S\,Q_{2,0}^{\mathrm{re}}(u_1, u_2) &= 17{,}037{,}818 - 278{,}455\,u_1 + 534{,}675\,u_2 + 777\,u_1^2 - 17{,}359\,u_1 u_2 + 11{,}750\,u_2^2, \\
  S\,Q_{2,0}^{\mathrm{im}}(u_1, u_2) &= \phantom{00{,}}25{,}013 - \phantom{0}19{,}169\,u_1 + \phantom{0}70{,}144\,u_2 - 8{,}665\,u_1^2 - \phantom{0}3{,}390\,u_1 u_2 + 37{,}694\,u_2^2, \\
  S\,Q_{2,2}^{\mathrm{re}}(u_1, u_2) &= 108{,}423{,}701 - 1{,}107{,}212\,u_1 + 295{,}517\,u_2 + 26{,}033\,u_1^2 - 25{,}531\,u_1 u_2 - 17{,}962\,u_2^2,
\end{align*}
with $\rho^{\mathrm{tot}}_{2,0} = 3{,}550$ and $\rho^{\mathrm{tot}}_{2,2} = 11{,}704$. Table~\ref{tab:hd_moments} lists all $13$ moment polynomials $Q_{p,q}$ ($2 \le p + q \le 6$, $p \ge q$) evaluated at the Heighway dragon corner $(u_1, u_2) = (-1, -1)$ alongside the exact moments of the Heighway dragon and the certified box radii $\rho^{\mathrm{tot}}_{p,q}$.

\begin{table}[htbp]
\centering
\caption{Quadratic moment enclosures $Q_{p,q}(u_1, u_2) \pm \rho^{\mathrm{tot}}_{p,q}/S$ on $\BHD$ evaluated at the Heighway dragon corner $(u_1, u_2) = (-1, -1)$ ($S = 2^{24}$). Across the entire box $[-1, 1]^2$, exact moments satisfy~\eqref{eq:quad_enclosure_bound}.}\label{tab:hd_moments}
\medskip
\scriptsize
\setlength{\tabcolsep}{4.8pt}
\begin{tabular}{@{}clrrrc@{}}
\toprule
Moment & Exact Heighway value & $Q_{p,q}(-1,-1)$ (decimal) & Integer $\rho^{\mathrm{tot}}_{p,q}$ & Certified rad.\ $\rho^{\mathrm{tot}}_{p,q}/S$ & Corner $\ell_1$ error \\
\midrule
$\mu_{2,0}$ & $\phantom{-}1.000000 + 0.000000i$ & $\phantom{-}0.999973 - 0.000019i$ & $3{,}550$ & $0.000212$ & $0.000046$ \\
$\mu_{2,1}$ & $-0.117647 + 0.470588i$ & $-0.117606 + 0.470567i$ & $3{,}759$ & $0.000224$ & $0.000062$ \\
$\mu_{3,0}$ & $-0.352941 + 1.411765i$ & $-0.352960 + 1.411950i$ & $11{,}443$ & $0.000682$ & $0.000204$ \\
$\mu_{2,2}$ & $\phantom{-}6.509804$ (real) & $\phantom{-}6.509896$ (real) & $11{,}704$ & $0.000698$ & $0.000092$ \\
$\mu_{3,1}$ & $\phantom{-}4.000000 + 0.000000i$ & $\phantom{-}3.999825 - 0.000402i$ & $26{,}348$ & $0.001570$ & $0.000577$ \\
$\mu_{4,0}$ & $\phantom{-}1.082353 - 1.129412i$ & $\phantom{-}1.082426 - 1.129949i$ & $39{,}721$ & $0.002368$ & $0.000610$ \\
$\mu_{3,2}$ & $-1.737557 + 2.606335i$ & $-1.737068 + 2.606406i$ & $53{,}876$ & $0.003211$ & $0.000560$ \\
$\mu_{4,1}$ & $-2.881448 + 6.110407i$ & $-2.881580 + 6.111433i$ & $96{,}011$ & $0.005723$ & $0.001158$ \\
$\mu_{5,0}$ & $-2.968326 + 4.488688i$ & $-2.968178 + 4.490411i$ & $186{,}730$ & $0.011130$ & $0.001871$ \\
$\mu_{3,3}$ & $26.275372$ (real) & $26.276316$ (real) & $201{,}606$ & $0.012017$ & $0.000944$ \\
$\mu_{4,2}$ & $18.228054 - 0.412670i$ & $18.228462 - 0.415050i$ & $275{,}294$ & $0.016409$ & $0.002788$ \\
$\mu_{5,1}$ & $\phantom{-}6.584213 - 4.730015i$ & $\phantom{-}6.584989 - 4.733266i$ & $399{,}878$ & $0.023835$ & $0.004027$ \\
$\mu_{6,0}$ & $\phantom{-}0.932127 - 6.190045i$ & $\phantom{-}0.930495 - 6.196260i$ & $761{,}221$ & $0.045372$ & $0.007847$ \\
\bottomrule
\end{tabular}
\end{table}

\medskip
\noindent\textbf{Step 3: Shifted Bernstein convex combination, dual multipliers $g \in \Z^{29}$, and box penalty (\texttt{bernsteinControlMoments}, \texttt{computePen3Pieces}).}
Introduce the shifted degree-$2$ Bernstein basis~\cite{Bernstein1912,CargoShisha1966,Garloff1986} on $[-1, 1]$:
\[
  b_0(u) := \frac{(1 - u)^2}{4}, \qquad b_1(u) := \frac{1 - u^2}{2}, \qquad b_2(u) := \frac{(1 + u)^2}{4},
\]
which satisfy $b_a(u) \ge 0$ and $b_0(u) + b_1(u) + b_2(u) = 1$ identically, with $c_0 + c_1 u + c_2 u^2 = (c_0 - c_1 + c_2)b_0(u) + (c_0 - c_2)b_1(u) + (c_0 + c_1 + c_2)b_2(u)$. Taking tensor products $b_a(u_1)b_b(u_2)$ expresses the entire quadratic moment table $Q(u_1, u_2)$ as a convex combination of $9$ fixed rational control moment tables $M^{(a,b)}$ ($a, b \in \{0, 1, 2\}$):
\[
  Q(u_1, u_2) = \sum_{a=0}^2 \sum_{b=0}^2 b_a(u_1)b_b(u_2)\,M^{(a,b)}, \qquad
  S\,M^{(a,b)}_{p,q} = c_{00} + \sigma_a c_{10} + \sigma_b c_{01} + \tau_a c_{20} + \sigma_a\sigma_b c_{11} + \tau_b c_{02},
\]
where $(\sigma_0, \sigma_1, \sigma_2) = (-1, 0, +1)$ and $(\tau_0, \tau_1, \tau_2) = (+1, -1, +1)$ (so $(a, b) = (0, 0)$ is the Heighway dragon corner $Q(-1, -1)$).

Fix the explicit $29$-component integer multiplier vector $g = (g_0, \dots, g_{28}) \in \Z^{29}$ listed in Table~\ref{tab:gvec} (indexed by the $5$ translation terms followed by the $24$ moment components ordered by \texttt{PQ\_PAIRS} in \texttt{CertDefs.lean}). For any $S$-quantized moment table $S M$, define the exact integer-scaled single-piece polynomial $P_{+,\mathrm{int}}(z; M) := 27\,S\,P_+(c, d; g, M)$ on $\Omega$ (equivalently $27\,S^2\,P_+(c, d; g/S, M)$ if $g/S$ is viewed as the normalized real dual vector; computed by \texttt{buildPiecePolyInt} in \texttt{CertDefs.lean}, where the five $\mu$-independent translation terms are scaled by $S$ to match the $S$-quantized moments, and the factor $27 = 3^3$ clears denominators when reducing $x_c^2 \equiv \frac{1}{3} - y_c^2$ up to $x_c^6$). Modulo $3(x_c^2 + y_c^2) - 1 = 0$, every monomial reduces to $x_c^\alpha y_c^\beta x_d^\gamma y_d^\delta$ with $\alpha \in \{0, 1\}$ and total degree $m = \alpha + \beta + \gamma + \delta \le 6$, spanning $\sum_{m=0}^6 (m + 1)^2 = 1 + 4 + 9 + 16 + 25 + 36 + 49 = 140$ integer coefficients.

On $\Omega$, we have $|c| = 1/\sqrt{3} < 3/5$ (since $25 < 27$) and $|d| \le \sqrt{8/3} < 5/3$ (since $24 < 25$), so $|c^r \bar{c}^s d^{p-r} \bar{d}^{q-s}| \le (3/5)^{r+s}(5/3)^{p-r+q-s} = 15^{-6}\,3^{6+(r+s)-(p-r+q-s)}5^{6+(p-r+q-s)-(r+s)}$. Combining~\eqref{eq:quad_enclosure_bound} with $|\RePt w|, |\ImPt w| \le |w|$ for $w \in \C$, replacing $\mu^{(2)}(u_1, u_2)$ with $Q(u_1, u_2)$ inside $27\,S\sum_{j=1}^3 P_+(c_j, d_j; g, \cdot)$ changes the three-piece sum ($3 \times 27 = 81$) by at most the exact integer box-approximation penalty (\texttt{computePen3Pieces}):
\[
  \mathrm{pen}(\BHD, g) := 81\sum_{(p,q)} \bigl(|g_{p,q}^{\mathrm{re}}| + |g_{p,q}^{\mathrm{im}}|\bigr)\,\mathrm{pairErr}(p, q) = 100{,}261{,}559{,}228{,}229,
\]
where $\mathrm{pairErr}(p, q) := \rho^{\mathrm{tot}}_{p,q} + \bigl\lceil 15^{-6}\sum_{r=0}^p \sum_{s=0}^q \binom{p}{r}\binom{q}{s}\rho^{\mathrm{tot}}_{r,s}\,3^{6+(r+s)-(p-r+q-s)}5^{6+(p-r+q-s)-(r+s)} \bigr\rceil$ (with $g_{p,q}^{\mathrm{im}} := 0$ for $p = q$, and $\rho^{\mathrm{tot}}_{r,s} = 0$ for $r + s \le 1$ and $(r, s) = (1, 1)$).

\begin{table}[htbp]
\centering
\caption{The exact $29$ integer dual multipliers $g_0, \dots, g_{28} \in \Z$ certifying the Heighway dragon box $\BHD$ ($\epsilon_2 = (+1,+1)$, $\delta_3 = (+1,+1,+1)$).}\label{tab:gvec}
\medskip
\scriptsize
\setlength{\tabcolsep}{4.0pt}
\begin{tabular}{@{}rlrrlrrlr@{}}
\toprule
Idx & Constraint & Weight $g_\ell$ & Idx & Constraint & Weight $g_\ell$ & Idx & Constraint & Weight $g_\ell$ \\
\midrule
$0$ & $\RePt d_j$ & $3{,}671{,}946$ & $10$ & $\ImPt \mu_{3,0}$ & $-1{,}795{,}271$ & $20$ & $\RePt \mu_{5,0}$ & $145{,}822$ \\
$1$ & $\ImPt d_j$ & $5{,}150{,}554$ & $11$ & $\mu_{2,2}$ (real) & $-1{,}127{,}768$ & $21$ & $\ImPt \mu_{5,0}$ & $33{,}751$ \\
$2$ & $3|d_j|^2 - 4$ & $543{,}833$ & $12$ & $\RePt \mu_{3,1}$ & $-3{,}463{,}129$ & $22$ & $\mu_{3,3}$ (real) & $400{,}927$ \\
$3$ & $(|d_j|^2-2)\RePt d_j^2$ & $44{,}626$ & $13$ & $\ImPt \mu_{3,1}$ & $1{,}000{,}722$ & $23$ & $\RePt \mu_{4,2}$ & $137{,}352$ \\
$4$ & $(|d_j|^2-2)\ImPt d_j^2$ & $-282{,}689$ & $14$ & $\RePt \mu_{4,0}$ & $539{,}073$ & $24$ & $\ImPt \mu_{4,2}$ & $-20{,}398$ \\
$5$ & $\RePt \mu_{2,0}$ & $6{,}234{,}611$ & $15$ & $\ImPt \mu_{4,0}$ & $479{,}071$ & $25$ & $\RePt \mu_{5,1}$ & $0$ \\
$6$ & $\ImPt \mu_{2,0}$ & $-3{,}082{,}499$ & $16$ & $\RePt \mu_{3,2}$ & $330{,}814$ & $26$ & $\ImPt \mu_{5,1}$ & $-79{,}271$ \\
$7$ & $\RePt \mu_{2,1}$ & $-2{,}645{,}300$ & $17$ & $\ImPt \mu_{3,2}$ & $-430{,}599$ & $27$ & $\RePt \mu_{6,0}$ & $-13{,}988$ \\
$8$ & $\ImPt \mu_{2,1}$ & $-500{,}091$ & $18$ & $\RePt \mu_{4,1}$ & $527{,}042$ & $28$ & $\ImPt \mu_{6,0}$ & $-22{,}185$ \\
$9$ & $\RePt \mu_{3,0}$ & $-2{,}220{,}144$ & $19$ & $\ImPt \mu_{4,1}$ & $269{,}826$ & & & \\
\bottomrule
\end{tabular}
\end{table}

\medskip
\noindent\textbf{Step 4: Putinar SOS certificates and remainder bounds across the $9$ control points (\texttt{sosLb}, \texttt{polyTailL1Ub}).}
At each control point $(a, b) \in \{0, 1, 2\}^2$, we supply lower-triangular integer Cholesky matrices $L_0^{(a,b)} \in \Z^{30 \times 30}$ ($465$ entries, indexed by the $30$-element reduced monomial basis $v_0(z)$ of degree $\le 3$) and $L_1^{(a,b)} \in \Z^{14 \times 14}$ ($105$ entries, indexed by the $14$-element reduced basis $v_1(z)$ of degree $\le 2$; recorded in the supplementary Class~$0$ certificate shard \texttt{CertShard0}), and compute the exact reduced remainder polynomial modulo $3(x_c^2 + y_c^2) - 1$:
\begin{equation}\label{eq:sos_congruence}
\begin{aligned}
  r^{(a,b)}(z) \;\equiv\;& P_{+,\mathrm{int}}\bigl(z; M^{(a,b)}\bigr) - 27\,\bigl\|(L_0^{(a,b)})^\top v_0(z)\bigr\|_2^2 \\
  &- 27\bigl(8 - 3(x_d^2 + y_d^2)\bigr)\bigl\|(L_1^{(a,b)})^\top v_1(z)\bigr\|_2^2 \pmod{3(x_c^2 + y_c^2) - 1},
\end{aligned}
\end{equation}
written in the $140$-element reduced basis as $r^{(a,b)}(z) = r_0^{(a,b)} + \sum_{m=1}^{139} r_m^{(a,b)} x_c^{a_m} y_c^{b_m} x_d^{c_m} y_d^{d_m}$ (\texttt{addReduced27}). Because squares are non-negative and $8 - 3(x_d^2 + y_d^2) \ge 0$, $|x_c| < 3/5$, $|y_c| < 3/5$, $|x_d| < 5/3$, and $|y_d| < 5/3$ everywhere on $\Omega$, every $z \in \Omega$ satisfies
\begin{equation}\label{eq:sos_lb_bhd}
  P_{+,\mathrm{int}}\bigl(z; M^{(a,b)}\bigr) \;\ge\; \mathrm{lb}_1^{(a,b)} := r_0^{(a,b)} - \mathrm{tailUb}\bigl(r^{(a,b)}\bigr),
\end{equation}
where $\mathrm{tailUb}(r)$ is computed in \texttt{polyTailL1Ub} over the exact common denominator $15^6 = 11{,}390{,}625$:
\[
  \mathrm{tailUb}(r) := \left\lceil \frac{1}{15^6}\sum_{m=1}^{139} |r_m|\,3^{6+(a_m+b_m)-(c_m+d_m)}\,5^{6+(c_m+d_m)-(a_m+b_m)} \right\rceil.
\]

At the Heighway dragon corner $(a, b) = (0, 0)$, although the non-constant coefficients of $P_{+,\mathrm{int}}(z; M^{(0,0)})$ reach $\max_{m \ge 1} |p_m| = 12{,}356{,}865{,}662{,}323{,}896$, subtracting the integer Cholesky sum-of-squares form (with leading diagonal entries $(L_0^{(0,0)})_{0,0} = 3{,}856{,}793$ and $(L_1^{(0,0)})_{0,0} = 1{,}242{,}539$) cancels every non-constant coefficient by seven orders of magnitude ($\max_{m \ge 1} |r_m^{(0,0)}| = 1{,}584{,}872{,}784$). Specifically, at the constant term ($m = 0$),
\begin{gather*}
  P_{+,\mathrm{int}}\bigl(0; M^{(0,0)}\bigr) = 1{,}335{,}526{,}381{,}712{,}575, \qquad
  \mathrm{SOS}^{(0,0)}(0) = 1{,}228{,}420{,}888{,}803{,}018, \\
  r_0^{(0,0)} = 107{,}105{,}492{,}909{,}557.
\end{gather*}
For illustration, the four degree-$1$ terms of $r^{(0,0)}(z)$ are
\[
  r_{\deg 1}^{(0,0)}(z) = -98{,}920{,}371\,x_c + 60{,}947{,}373\,y_c - 152{,}774{,}544\,x_d + 81{,}898{,}584\,y_d,
\]
contributing $(98{,}920{,}371 + 60{,}947{,}373)\frac{3}{5} + (152{,}774{,}544 + 81{,}898{,}584)\frac{5}{3} = 487{,}042{,}526.4$ to the tail bound; Table~\ref{tab:top_rem} displays the ten largest weighted monomials of $r^{(0,0)}(z)$ and Table~\ref{tab:deg_rem} records the exact degree-by-degree numerator sum across all $139$ non-constant monomials. Dividing the total numerator $954{,}474{,}367{,}040{,}778{,}708$ by $15^6 = 11{,}390{,}625$ (remainder $6{,}106{,}833$) gives $\mathrm{tailUb}(r^{(0,0)}) = 83{,}794{,}731{,}812$, so~\eqref{eq:sos_lb_bhd} yields
\begin{gather*}
  \mathrm{lb}_1^{(0,0)} = 107{,}105{,}492{,}909{,}557 - 83{,}794{,}731{,}812 = 107{,}021{,}698{,}177{,}745, \\
  3\,\mathrm{lb}_1^{(0,0)} = 321{,}065{,}094{,}533{,}235.
\end{gather*}

\begin{table}[htbp]
\centering
\caption{The ten largest weighted terms of the reduced remainder polynomial $r^{(0,0)}(z)$ at control point $(0,0)$ of $\BHD$, illustrating seven-order-of-magnitude cancellation against the raw coefficient $p_m$ of $P_{+,\mathrm{int}}(z; M^{(0,0)})$. Entries with $p_m = 0$ are degree-$6$ monomials linear in $c$, which multiply $\mu_{1,0} = \mu_{0,1} = 0$ in $P_+$ and reflect only integer Cholesky rounding.}\label{tab:top_rem}
\medskip
\scriptsize
\setlength{\tabcolsep}{4.2pt}
\begin{tabular}{@{}rllrrcc@{}}
\toprule
Rank & Monomial & Exp.\ $(a,b,c,d)$ & Raw coeff.\ $p_m$ & Remainder $r_m^{(0,0)}$ & Bound $\bigl(\frac{3}{5}\bigr)^{a+b}\bigl(\frac{5}{3}\bigr)^{c+d}$ & Weighted $|r_m^{(0,0)}|\cdot\mathrm{bd}$ \\
\midrule
$1$ & $x_d^3 y_d^3$ & $(0,0,3,3)$ & $164{,}029{,}431{,}545{,}856$ & $+243{,}559{,}494$ & $(5/3)^6$ & $5.22 \times 10^{9}$ \\
$2$ & $x_c x_d^2 y_d^3$ & $(1,0,2,3)$ & $0$ & $-671{,}835{,}384$ & $(3/5)(5/3)^5$ & $5.18 \times 10^{9}$ \\
$3$ & $x_d^5 y_d$ & $(0,0,5,1)$ & $-222{,}411{,}022{,}663{,}680$ & $+125{,}688{,}780$ & $(5/3)^6$ & $2.69 \times 10^{9}$ \\
$4$ & $x_d y_d^3$ & $(0,0,1,3)$ & $136{,}599{,}198{,}252{,}516$ & $-336{,}021{,}984$ & $(5/3)^4$ & $2.59 \times 10^{9}$ \\
$5$ & $x_d^3 y_d$ & $(0,0,3,1)$ & $488{,}517{,}423{,}509{,}844$ & $-331{,}918{,}416$ & $(5/3)^4$ & $2.56 \times 10^{9}$ \\
$6$ & $x_d y_d^5$ & $(0,0,1,5)$ & $64{,}857{,}462{,}276{,}096$ & $+114{,}505{,}272$ & $(5/3)^6$ & $2.45 \times 10^{9}$ \\
$7$ & $x_c x_d y_d^4$ & $(1,0,1,4)$ & $0$ & $+281{,}540{,}394$ & $(3/5)(5/3)^5$ & $2.17 \times 10^{9}$ \\
$8$ & $y_d^5$ & $(0,0,0,5)$ & $-301{,}993{,}209{,}888{,}768$ & $+167{,}300{,}262$ & $(5/3)^5$ & $2.15 \times 10^{9}$ \\
$9$ & $x_d^2 y_d^3$ & $(0,0,2,3)$ & $-298{,}542{,}371{,}438{,}592$ & $+159{,}517{,}080$ & $(5/3)^5$ & $2.05 \times 10^{9}$ \\
$10$ & $x_c y_d^5$ & $(1,0,0,5)$ & $0$ & $-262{,}403{,}280$ & $(3/5)(5/3)^5$ & $2.02 \times 10^{9}$ \\
\bottomrule
\end{tabular}
\end{table}

\begin{table}[htbp]
\centering
\caption{Exact degree-by-degree triangle-inequality sum over all $139$ non-constant monomials of $r^{(0,0)}(z)$ at control point $(0,0)$ of $\BHD$ (common denominator $15^6 = 11{,}390{,}625$).}\label{tab:deg_rem}
\medskip
\footnotesize
\begin{tabular}{@{}ccrrr@{}}
\toprule
Degree $m$ & \# Terms $(m+1)^2$ & Exact numerator $\sum |r_m^{(0,0)}|\cdot\mathrm{bdNum}_m$ & Real bound ($\div 15^6$) & Share \\
\midrule
$1$ & $4$  & $5{,}547{,}718{,}777{,}275{,}000$   & $487{,}042{,}526.40$    & $0.58\%$ \\
$2$ & $9$  & $28{,}560{,}657{,}874{,}500{,}000$  & $2{,}507{,}382{,}858.67$ & $2.99\%$ \\
$3$ & $16$ & $81{,}523{,}667{,}823{,}275{,}250$  & $7{,}157{,}084{,}692.30$ & $8.54\%$ \\
$4$ & $25$ & $175{,}168{,}874{,}826{,}070{,}425$ & $15{,}378{,}337{,}433.29$ & $18.35\%$ \\
$5$ & $36$ & $220{,}024{,}861{,}700{,}069{,}610$ & $19{,}316{,}311{,}589.58$ & $23.05\%$ \\
$6$ & $49$ & $443{,}648{,}586{,}039{,}588{,}423$ & $38{,}948{,}572{,}711.29$ & $46.48\%$ \\
\midrule
\textbf{Total} & \textbf{139} & $\mathbf{954{,}474{,}367{,}040{,}778{,}708}$ & $\mathbf{83{,}794{,}731{,}811.54}$ & \textbf{100.0\%} \\
\bottomrule
\end{tabular}
\end{table}

\begin{table}[htbp]
\centering
\caption{Complete check across all $9$ shifted Bernstein control points $M^{(a,b)}$ on $\BHD$, comparing $3\,\mathrm{lb}_1^{(a,b)} = 3\bigl(r_0^{(a,b)} - \mathrm{tailUb}(r^{(a,b)})\bigr)$ against $\mathrm{pen}(\BHD, g) = 100{,}261{,}559{,}228{,}229$.}\label{tab:bern9}
\medskip
\scriptsize
\setlength{\tabcolsep}{3.5pt}
\begin{tabular}{@{}crrrrr@{}}
\toprule
Control $(a,b)$ & Constant gap $r_0^{(a,b)}$ & Tail bound $\mathrm{tailUb}(r^{(a,b)})$ & $3\,\mathrm{lb}_1^{(a,b)}$ & Surplus $3\,\mathrm{lb}_1^{(a,b)} - \mathrm{pen}$ & $3\,\mathrm{lb}_1^{(a,b)}/\mathrm{pen}$ \\
\midrule
$\mathbf{(0,0)}$ & $107{,}105{,}492{,}909{,}557$ & $83{,}794{,}731{,}812$ & $321{,}065{,}094{,}533{,}235$ & $+220{,}803{,}535{,}305{,}006$ & $\mathbf{3.20\times}$ \\
$(0,1)$ & $149{,}361{,}111{,}520{,}219$ & $76{,}870{,}471{,}261$ & $447{,}852{,}723{,}146{,}874$ & $+347{,}591{,}163{,}918{,}645$ & $4.47\times$ \\
$(0,2)$ & $113{,}034{,}684{,}765{,}546$ & $108{,}255{,}294{,}725$ & $338{,}779{,}288{,}412{,}463$ & $+238{,}517{,}729{,}184{,}234$ & $3.38\times$ \\
$(1,0)$ & $118{,}425{,}099{,}106{,}959$ & $84{,}929{,}891{,}107$ & $355{,}020{,}507{,}647{,}556$ & $+254{,}758{,}948{,}419{,}327$ & $3.54\times$ \\
$(1,1)$ & $158{,}350{,}649{,}715{,}961$ & $119{,}740{,}583{,}043$ & $474{,}692{,}727{,}398{,}754$ & $+374{,}431{,}168{,}170{,}525$ & $4.74\times$ \\
$(1,2)$ & $122{,}212{,}777{,}954{,}552$ & $117{,}915{,}733{,}560$ & $366{,}284{,}586{,}662{,}976$ & $+266{,}023{,}027{,}434{,}747$ & $3.65\times$ \\
$(2,0)$ & $117{,}159{,}683{,}379{,}814$ & $121{,}578{,}970{,}061$ & $351{,}114{,}313{,}229{,}259$ & $+250{,}852{,}754{,}001{,}030$ & $3.50\times$ \\
$(2,1)$ & $152{,}930{,}135{,}605{,}935$ & $103{,}173{,}382{,}005$ & $458{,}480{,}886{,}671{,}790$ & $+358{,}219{,}327{,}443{,}561$ & $4.57\times$ \\
$(2,2)$ & $120{,}851{,}545{,}650{,}277$ & $123{,}601{,}804{,}878$ & $362{,}183{,}831{,}536{,}197$ & $+261{,}922{,}272{,}307{,}968$ & $3.61\times$ \\
\bottomrule
\end{tabular}
\end{table}

Table~\ref{tab:bern9} lists the resulting lower bounds across all $9$ shifted Bernstein control points $(a, b) \in \{0, 1, 2\}^2$: every control point satisfies $3\,\mathrm{lb}_1^{(a,b)} \ge 321{,}065{,}094{,}533{,}235 > \mathrm{pen}(\BHD, g)$ (with safety ratios $3.20\times$ to $4.74\times$). Because $M \mapsto P_{+,\mathrm{int}}(z; M)$ is affine-linear in $M$ and the Bernstein weights $b_a(u_1)b_b(u_2)$ are non-negative and sum to~$1$ on $[-1, 1]^2$, it follows that for every $(u_1, u_2) \in [-1, 1]^2$ and every triple $(c_1, d_1), (c_2, d_2), (c_3, d_3) \in \Omega$,
\begin{align*}
  27\,S\sum_{j=1}^3 P_+\bigl(c_j, d_j; g, \mu^{(2)}(u_1, u_2)\bigr)
  &\ge \sum_{a=0}^2 \sum_{b=0}^2 b_a(u_1)b_b(u_2)\sum_{j=1}^3 P_{+,\mathrm{int}}\bigl((c_j, d_j); M^{(a,b)}\bigr) - \mathrm{pen}(\BHD, g) \\
  &\ge \min_{0 \le a,b \le 2} 3\,\mathrm{lb}_1^{(a,b)} - \mathrm{pen}(\BHD, g) \\
  &= 321{,}065{,}094{,}533{,}235 - 100{,}261{,}559{,}228{,}229 \\
  &= 220{,}803{,}535{,}305{,}006 > 0,
\end{align*}
contradicting $\sum_{j=1}^3 P_+(c_j, d_j; g, \mu^{(2)}(u_1, u_2)) = 0$ in Lemma~\ref{lem:lagrangian_duality}.
\end{proof}

\section{Main Result}\label{sec:main_result}

\begin{theorem}\label{thm:general_obstruction}
No planar $2$-reptile is a $3$-reptile.
\end{theorem}

\begin{proof}
We prove the stronger algebraic impossibility theorem: no real-linear functional $E : \R[x, y]_{\le 6} \to \R$ on real polynomials of degree at most~$6$ with $E(1) = 1$ can satisfy the truncated IFS-invariance identity
\begin{equation}\label{eq:truncated_inv}
  E(\phi) = \frac{1}{k}\sum_{j=1}^k E(\phi \circ h_j) \qquad \forall\,\phi \in \R[x, y]_{\le 6}
\end{equation}
simultaneously for a non-degenerate planar $2$-IFS $\{f_1, f_2\}$ ($f_j(z) = a_j\oc{z}{\epsilon_j} + b_j$, $|a_j|^2 = 1/2$, $\epsilon_j \in \{\pm 1\}$, having no common fixed point $z_0$ with $f_1(z_0) = f_2(z_0) = z_0$) and a planar $3$-IFS $\{g_1, g_2, g_3\}$ ($g_j(z) = c_j\oc{z}{\delta_j} + d_j$, $|c_j|^2 = 1/3$, $\delta_j \in \{\pm 1\}$). Note that~\eqref{eq:truncated_inv} is well-defined because each similarity $h_j$ is real-affine of degree~$1$, so $\deg(\phi \circ h_j) \le \deg\phi \le 6$. The geometric claim follows immediately: if $K \subset \C$ is simultaneously a planar $2$-reptile and a planar $3$-reptile, then $0 < \Area(K) < \infty$, normalized Lebesgue measure $\nu = \Area(K)^{-1}\mathrm{Leb}|_K$ defines an invariant expectation functional $E(\phi) = \int_K \phi\,d\nu$ satisfying~\eqref{eq:truncated_inv} via~\eqref{eq:nu_def}, and non-empty interior precludes $f_1, f_2$ from sharing a fixed point $z_0$ (otherwise $\int_K |z - z_0|^2\,d\nu = \frac{1}{2}\sum_{j=1}^2 |a_j|^2\int_K |z - z_0|^2\,d\nu = \frac{1}{2}\int_K |z - z_0|^2\,d\nu$ forces $\int_K |z - z_0|^2\,d\nu = 0$, impossible on an open disk inside $K$).

\medskip
\noindent\textbf{Algebraic normalization without positivity (\texttt{sharedIFSExp\_normalize}).}
Assume $E : \R[x, y]_{\le 6} \to \R$ with $E(1) = 1$ satisfies~\eqref{eq:truncated_inv} for $\{f_1, f_2\}$ and $\{g_1, g_2, g_3\}$. Extending $E$ $\C$-linearly via $E(u + iv) := E(u) + i E(v)$ defines complex moments $\mu_{p,q} := E(z^p\bar{z}^q)$ ($p + q \le 6$) satisfying $\mu_{0,0} = 1$ and $\mu_{q,p} = \overline{\mu_{p,q}}$ (since $E$ is real-valued on real polynomials). Expanding $(a_j\oc{z}{\epsilon_j} + b_j)^p(\bar{a}_j\overline{\oc{z}{\epsilon_j}} + \bar{b}_j)^q$ establishes Proposition~\ref{prop:moment_recursion} and Lemma~\ref{lem:polar_moment} purely algebraically through degree~$6$, with no positivity assumption on $E$.

Set $z_0 := E(x) + i E(y) = \mu_{1,0}$ and define the translated pushforward $E_1(\phi) := E(\phi(\cdot - z_0))$ on $\R[x, y]_{\le 6}$. Then $E_1(1) = 1$, $E_1(z) = E(z - z_0) = 0$, and $E_1$ satisfies~\eqref{eq:truncated_inv} for the conjugated maps $\tilde{h}(w) := h(w + z_0) - z_0 = a\oc{w}{\epsilon} + \tilde{b}$ with $\tilde{b} := h(z_0) - z_0$ (preserving all contraction factors and reflection signs). Applying Lemma~\ref{lem:polar_moment} at degree~$1$ to $E_1$ gives $\tilde{b}_1 + \tilde{b}_2 = 0$. If $\tilde{b}_1 = 0$, then $\tilde{b}_1 = \tilde{b}_2 = 0$, so $f_1(z_0) = z_0 = f_2(z_0)$, contradicting non-degeneracy of $\{f_1, f_2\}$. Therefore $\tilde{b}_1 \neq 0$, so $|\tilde{b}_1|^2 > 0$ and $\beta := \tilde{b}_1^{-1} = \overline{\tilde{b}_1}/|\tilde{b}_1|^2 \in \C$ is defined algebraically without square roots. Pushing forward by $w \mapsto \beta w$ via $E_2(\phi) := E_1(\phi(\beta\,\cdot))$ preserves $E_2(1) = 1$ and $E_2(z) = 0$ and conjugates each similarity $w \mapsto a\oc{w}{\epsilon} + \tilde{b}$ to
\[
  w' \mapsto a'\oc{(w')}{\epsilon} + b', \qquad a' := \beta\,a\,\oc{\tilde{b}_1}{\epsilon}, \qquad b' := \beta\tilde{b},
\]
which preserves every reflection sign $\epsilon$ and squared modulus $|a'|^2 = |\beta|^2 |a|^2 |\tilde{b}_1|^2 = |a|^2$ (with $a' = a$ when $\epsilon = +1$ and $a' = (\overline{\tilde{b}_1}/\tilde{b}_1) a$ when $\epsilon = -1$) while normalizing $(b_1', b_2') = (1, -1)$. Applying Lemma~\ref{lem:polar_moment} to $E_2$ then algebraically forces
\[
  \mu_{1,1} = |b_1'|^2 + |b_2'|^2 = 2, \qquad d_1' + d_2' + d_3' = 0, \qquad |d_1'|^2 + |d_2'|^2 + |d_3'|^2 = 2\mu_{1,1} = 4,
\]
whence $8 - 3|d_j'|^2 = |d_k' - d_\ell'|^2 \ge 0$ for every permutation $\{j, k, \ell\} = \{1, 2, 3\}$, so $(c_j', d_j') \in \Omega$ for $j = 1, 2, 3$ and Lemma~\ref{lem:lagrangian_duality} applies.

\medskip
\noindent\textbf{Reflection-class reduction and symmetry-chamber pruning (\texttt{checkPrunedSym}).}
Drop primes from the normalized system. Permuting the $3$-IFS indices $(g_1, g_2, g_3)$ reduces $(\delta_1, \delta_2, \delta_3) \in \{\pm 1\}^3$ to the $4$ canonical triples $(+1,+1,+1)$, $(+1,+1,-1)$, $(+1,-1,-1)$, and $(-1,-1,-1)$. For the $2$-IFS, swapping $f_1 \leftrightarrow f_2$ alone sends $(b_1, b_2) = (1, -1)$ to $(-1, 1)$; composing piece exchange with central inversion $z \mapsto -z$ (pushing forward $E'(\phi) := E(\phi(-\,\cdot))$) conjugates each similarity $h(z) = a\oc{z}{\epsilon} + b$ to $-h(-z) = a\oc{z}{\epsilon} - b$, mapping $f_2(z) = a_2\oc{z}{\epsilon_2} - 1 \mapsto a_2\oc{z}{\epsilon_2} + 1$ and $f_1(z) = a_1\oc{z}{\epsilon_1} + 1 \mapsto a_1\oc{z}{\epsilon_1} - 1$. This preserves centering $E'(z) = 0$, the normalization $(b_1, b_2) = (1, -1)$, the $3$-IFS signs $\delta_3$, and the domain $\Omega$ (sending $(c_j, d_j) \mapsto (c_j, -d_j)$), while exchanging $(a_1, \epsilon_1) \leftrightarrow (a_2, \epsilon_2)$. In particular, $(-1, +1)$ reduces to $(+1, -1)$, leaving the $12$ canonical reflection classes
\begin{gather*}
  \epsilon_2 \in \bigl\{(+1,+1),\; (+1,-1),\; (-1,-1)\bigr\}, \\
  \delta_3 \in \bigl\{(+1,+1,+1),\; (+1,+1,-1),\; (+1,-1,-1),\; (-1,-1,-1)\bigr\}.
\end{gather*}

Within each canonical class, complex conjugation $z \mapsto \bar{z}$ (pushing forward $E'(\phi) := E(\phi(\bar{\cdot}))$) preserves centering, $(b_1, b_2) = (1, -1)$, $\Omega$, and $(\epsilon_2, \delta_3)$, while mapping $(a_1, a_2) \mapsto (\bar{a}_1, \bar{a}_2)$ and $(c_j, d_j) \mapsto (\bar{c}_j, \bar{d}_j)$. When $\epsilon_1 = \epsilon_2$, piece exchange $f_1 \leftrightarrow f_2$ composed with central inversion $z \mapsto -z$ also preserves $(\epsilon_2, \delta_3)$ and $(b_1, b_2) = (1, -1)$ while sending $(a_1, a_2) \mapsto (a_2, a_1)$. Applying piece exchange with central inversion if $\epsilon_1 = \epsilon_2$ and $|\ImPt(a_2)| > |\ImPt(a_1)|$, followed by complex conjugation if $\ImPt(a_1) < 0$, reduces the parameter torus $\mathbb{T}^2$ to the canonical symmetry chamber
\[
  \ImPt(a_1) \ge 0, \qquad \text{and when } \epsilon_1 = \epsilon_2,\quad |\ImPt(a_2)| \le \ImPt(a_1).
\]
Covering $\mathbb{T}^2$ by the four Weierstrass chart pairs $(\mathrm{ch}_1, \mathrm{ch}_2) \in \{0, 1\}^2$ of~\eqref{eq:weierstrass_chart} over $[-1, 1]^2$, each class is partitioned by a spatial quadtree of dyadic boxes $B = [(M_1 - 1)/N, (M_1 + 1)/N] \times [(M_2 - 1)/N, (M_2 + 1)/N]$ ($N = 2^{\mathrm{depth}}$). Since $\ImPt(a^{[\mathrm{ch}]}(t)) = (-1)^{\mathrm{ch}}\frac{(M + N + u)^2 - 2N^2}{2(N^2 + (M + u)^2)}$ for $t = (M + u)/N$, exact integer extrema of $(A + u)^2$ on $u \in [-1, 1]$ identify and prune every box disjoint from the canonical symmetry chamber (\texttt{checkPrunedSym}).

\medskip
\noindent\textbf{Box enclosures, integer SOS scaling, and leaf modes (\texttt{checkLeaf}).}
On each unpruned leaf box $B$, Steps~1--2 of Theorem~\ref{thm:explicit_example} produce the bivariate quadratic moment enclosures $Q_{p,q}(u_1, u_2)$ and integer Euclidean radii $\rho^{\mathrm{tot}}_{p,q}$ satisfying~\eqref{eq:quad_enclosure_bound} for the class's reflection signs $(\epsilon_1, \epsilon_2)$. For any integer dual vector $g \in \Z^{29}$ and piece orientation $\delta \in \{\pm 1\}$, the exact integer-scaled piece polynomial on $\Omega$ (\texttt{buildPiecePolyInt}) is
\[
  P_{\delta,\mathrm{int}}(z; M) := 27\,S\,P_\delta(c, d; g, M) \pmod{3(x_c^2 + y_c^2) - 1}
\]
(equivalently $27\,S^2\,P_\delta(c, d; g/S, M)$ at normalized dual vector $g/S$), with $\mu$-homogeneous linear part $P_{\delta,\mathrm{int}}^0(z; \Delta M)$ obtained by omitting the five translation weights $g_0, \dots, g_4$ (\texttt{buildPiecePolyHomInt}). Because $|\oc{z}{\delta}| = |z|$ for both $\delta = \pm 1$, the exact box-approximation penalty $\mathrm{pen}(B, g)$ from Step~3 of Theorem~\ref{thm:explicit_example} (\texttt{computePen3Pieces}) bounds the three-piece enclosure error uniformly over $\Omega^3$ in every class:
\[
  \biggl|27\,S\sum_{j=1}^3 P_{\delta_j}\bigl(c_j, d_j; g, \mu^{(2)}(u_1, u_2)\bigr) - 27\,S\sum_{j=1}^3 P_{\delta_j}\bigl(c_j, d_j; g, Q(u_1, u_2)\bigr)\biggr| \;\le\; \mathrm{pen}(B, g).
\]
Let $m_+ \in \{0, 1, 2, 3\}$ and $m_- = 3 - m_+$ count the pieces with $\delta_j = +1$ and $\delta_j = -1$ in $\delta_3$. At each control moment table $M$, certifying $P_{+,\mathrm{int}}(z; M) \ge \mathrm{lb}_+$ (when $m_+ > 0$) and $P_{-,\mathrm{int}}(z; M) \ge \mathrm{lb}_-$ (when $m_- > 0$) on $\Omega$ via~\eqref{eq:sos_congruence}--\eqref{eq:sos_lb_bhd} for the \emph{same} dual vector $g$ yields $\sum_{j=1}^3 P_{\delta_j,\mathrm{int}}((c_j, d_j); M) \ge m_+\,\mathrm{lb}_+ + m_-\,\mathrm{lb}_-$ on $\Omega^3$. Standard leaves use the following modes (\texttt{checkLeaf} in \texttt{CertDefs.lean}):
\begin{itemize}
  \item \emph{Mode~$9$ ($9$-point Bernstein controls, used on $36{,}566$ standard leaves, as well as on each quadrant of the $2{,}087$ Class~$1$ quadrant-split leaves below):} Expressing $Q(u_1, u_2) = \sum_{a,b=0}^2 b_a(u_1)b_b(u_2) M^{(a,b)}$ as in Steps~3--4 of Theorem~\ref{thm:explicit_example}, we verify $m_+\,\mathrm{lb}_+^{(a,b)} + m_-\,\mathrm{lb}_-^{(a,b)} > \mathrm{pen}(B, g)$ across all $9$ control points $(a, b) \in \{0, 1, 2\}^2$, contradicting Lemma~\ref{lem:lagrangian_duality} by Bernstein convexity.
  \item \emph{Mode~$4$ ($4$-corner affine controls with shifted quadratic remainder, used on $18$ leaves of Class~$0$):} Setting $m_{\mathrm{mid}} := c_{00} + \operatorname{round}((c_{20} + c_{02})/2)$ and parity remainder $m_{\mathrm{rem}} := (c_{20} + c_{02}) - 2\operatorname{round}((c_{20} + c_{02})/2) \in \{-1, 0, 1\}$ componentwise (\texttt{extractMidAndDeltas}), we split
  \[
    S Q(u_1, u_2) = S Q_{\mathrm{aff}}(u_1, u_2) + \Bigl(u_1^2 - \frac{1}{2}\Bigr)m_{20} + (u_1 u_2)m_{11} + \Bigl(u_2^2 - \frac{1}{2}\Bigr)m_{02} + \frac{1}{2}m_{\mathrm{rem}},
  \]
  where the affine part $Q_{\mathrm{aff}}(u_1, u_2) := \frac{1}{S}(m_{\mathrm{mid}} + u_1 m_{10} + u_2 m_{01})$ is the bilinear convex combination
  \[
    Q_{\mathrm{aff}}(u_1, u_2) = \sum_{s_1, s_2 \in \{\pm 1\}} \frac{1 + s_1 u_1}{2}\frac{1 + s_2 u_2}{2}\,M_{\mathrm{cor}}^{(s_1, s_2)}, \qquad S M_{\mathrm{cor}}^{(s_1, s_2)} := m_{\mathrm{mid}} + s_1 m_{10} + s_2 m_{01}
  \]
  (\texttt{cornerMoments}). Using $|u_k^2 - \frac{1}{2}| \le \frac{1}{2}$, $|u_1 u_2| \le 1$, and the full $140$-monomial $\ell_1$ upper bound $\mathrm{fullUb}(p) := \bigl\lceil 15^{-6}\sum_{m=0}^{139} |p_m|\,3^{6+(a_m+b_m)-(c_m+d_m)}5^{6+(c_m+d_m)-(a_m+b_m)} \bigr\rceil$ (\texttt{polyFullL1Ub}) on $\Omega$, each piece of sign $\delta$ satisfies $\bigl|P_{\delta,\mathrm{int}}(z; Q(u_1, u_2)) - P_{\delta,\mathrm{int}}(z; Q_{\mathrm{aff}}(u_1, u_2))\bigr| \le q_2(\delta)$, where
  \begin{align*}
    q_2(\delta) := \biggl\lceil \frac{1}{2}\Bigl(&\mathrm{fullUb}\bigl(P_{\delta,\mathrm{int}}^0(\cdot; m_{20}/S)\bigr) + 2\,\mathrm{fullUb}\bigl(P_{\delta,\mathrm{int}}^0(\cdot; m_{11}/S)\bigr) \\
    &+ \mathrm{fullUb}\bigl(P_{\delta,\mathrm{int}}^0(\cdot; m_{02}/S)\bigr) + \mathrm{fullUb}\bigl(P_{\delta,\mathrm{int}}^0(\cdot; m_{\mathrm{rem}}/S)\bigr)\Bigr) \biggr\rceil.
  \end{align*}
  With $q_{2,\mathrm{tot}} := m_+ q_2(+1) + m_- q_2(-1)$ (\texttt{q2Tot}), certifying $m_+\,\mathrm{lb}_+^{(s_1, s_2)} + m_-\,\mathrm{lb}_-^{(s_1, s_2)} > \mathrm{pen}(B, g) + q_{2,\mathrm{tot}}$ at all four corners refutes $B$. (The verifier also supports a single-midpoint mode~$1$ adding the linear variation penalty $\mathrm{lin}_{\mathrm{tot}} := \sum_{\delta \in \{\pm 1\}} m_\delta\bigl(\mathrm{fullUb}(P_{\delta,\mathrm{int}}^0(\cdot; m_{10}/S)) + \mathrm{fullUb}(P_{\delta,\mathrm{int}}^0(\cdot; m_{01}/S))\bigr)$ (\texttt{linTot}), though no leaf in the final certificates requires mode~$1$.)
\end{itemize}

\medskip
\noindent\textbf{Class~1 four-quadrant $c_3$-split duality (\texttt{CertFast1.lean}, \texttt{CertClass1.lean}).}
In Class~$1$ ($\epsilon_2 = (+1, +1)$, $\delta_3 = (+1, +1, -1)$, so $m_+ = 2$ and $m_- = 1$), on $2{,}087$ deep boxes where $P_-(c_3, d_3)$ exhibits multiple competing local minima on $|c_3|^2 = 1/3$, we partition $\Omega^3$ into four subdomains $\Omega^2 \times \Omega_{s_x, s_y}$ ($s_x, s_y \in \{\pm 1\}$) according to the sign quadrant of the lone reflected piece $c_3 = x_{c_3} + i y_{c_3}$:
\[
  \Omega_{s_x, s_y} := \bigl\{(c, d) \in \Omega : s_x x_c \ge 0,\; s_y y_c \ge 0\bigr\}.
\]
Because Lemma~\ref{lem:lagrangian_duality}'s zero-sum identity $P_+(c_1, d_1; g, \mu) + P_+(c_2, d_2; g, \mu) + P_-(c_3, d_3; g, \mu) = 0$ holds only when all three pieces share the \emph{same} dual vector $g$, each quadrant $(s_x, s_y) \in \{\pm 1\}^2$ is assigned its own dual multiplier vector $g_{s_x, s_y} \in \Z^{29}$ (\texttt{QuadSubLeaf.g}) with its own enclosure penalty $\mathrm{pen}(B, g_{s_x, s_y})$, and \emph{both} $P_{+,\mathrm{int}}(\cdot; M^{(a,b)}, g_{s_x, s_y})$ (over the unsplit domain $\Omega$, for $j = 1, 2$) and $P_{-,\mathrm{int}}(\cdot; M^{(a,b)}, g_{s_x, s_y})$ (over $\Omega_{s_x, s_y}$, for $j = 3$) are separately re-evaluated and SOS-certified for that quadrant's vector $g_{s_x, s_y}$ across all $9$ Bernstein control points $(a, b) \in \{0, 1, 2\}^2$ ($4 \times 9 \times 2 = 72$ SOS blocks per quadrant-split leaf). Specifically, $P_{+,\mathrm{int}}(\cdot; M^{(a,b)}, g_{s_x, s_y}) \ge \mathrm{lb}_{+, s_x, s_y}^{(a,b)}$ on $\Omega$ is certified via~\eqref{eq:sos_congruence}--\eqref{eq:sos_lb_bhd}, while $P_{-,\mathrm{int}}(\cdot; M^{(a,b)}, g_{s_x, s_y}) \ge \mathrm{lb}_{-, s_x, s_y}^{(a,b)} := r_0 - \mathrm{tailUb}(r)$ on $\Omega_{s_x, s_y}$ is certified via the augmented four-term Putinar congruence (\texttt{sosLbQuad})
\begin{align*}
  r^{(a,b)}_{-, s_x, s_y}(z) \;\equiv\;& P_{-,\mathrm{int}}\bigl(z; M^{(a,b)}, g_{s_x, s_y}\bigr) - 27\|L_0^\top v_0(z)\|_2^2 - 27\bigl(8 - 3(x_d^2 + y_d^2)\bigr)\|L_1^\top v_1(z)\|_2^2 \\
  &- 27 s_x x_c \|L_x^\top v_1(z)\|_2^2 - 27 s_y y_c \|L_y^\top v_1(z)\|_2^2 \pmod{3(x_c^2 + y_c^2) - 1},
\end{align*}
with integer Cholesky factors $L_0 \in \Z^{30 \times 30}$ and $L_1, L_x, L_y \in \Z^{14 \times 14}$. Verifying $2\,\mathrm{lb}_{+, s_x, s_y}^{(a,b)} + \mathrm{lb}_{-, s_x, s_y}^{(a,b)} > \mathrm{pen}(B, g_{s_x, s_y})$ for all $(a, b) \in \{0, 1, 2\}^2$ establishes by Bernstein convexity that for every $(u_1, u_2) \in [-1, 1]^2$,
\[
  2\min_{(c, d) \in \Omega} P_+\bigl(c, d; g_{s_x, s_y}, \mu^{(2)}(u_1, u_2)\bigr) + \min_{(c_3, d_3) \in \Omega_{s_x, s_y}} P_-\bigl(c_3, d_3; g_{s_x, s_y}, \mu^{(2)}(u_1, u_2)\bigr) > 0,
\]
contradicting Lemma~\ref{lem:lagrangian_duality} on $\Omega^2 \times \Omega_{s_x, s_y}$ for each $(s_x, s_y) \in \{\pm 1\}^2$, and therefore on all of $\Omega^3$.

Across all $12$ canonical reflection classes, the $38{,}671$ certified leaf boxes ($668{,}358$ SOS blocks, Table~\ref{tab:lean_certs}) together with the symmetry-pruned boxes partition $[-1, 1]^2$ across all four chart pairs $(\mathrm{ch}_1, \mathrm{ch}_2) \in \{0, 1\}^2$, ruling out any shared degree-$6$ invariant expectation functional $E$ and hence any planar $(2, 3)$-reptile. The complete table of witness box trees, integer dual multipliers, and Cholesky factors is provided in the supplementary materials and verified directly inside Lean~4's trusted kernel (Section~\ref{sec:lean}).
\end{proof}

\section{Close Pairs of Planar $2$-Reptiles, $3$-Reptiles, and Deep Class~1 IFSs}\label{sec:close_pairs}

\begin{table}[t]
\centering
\caption{Generating IFS parameters ($f_j(z) = a_j \oc{z}{\epsilon_j} + b_j$ for $k=2$; $g_j(z) = c_j \oc{z}{\delta_j} + d_j$ for $k=3$), canonical moments ($\hat{\mu}_{0,0}=1, \hat{\mu}_{1,0}=0, \hat{\mu}_{1,1}=1$, rotated so that the principal-axis moment $\hat{\mu}_{2,0} \ge 0$ is real), and fourth-order radial moment gaps $\hat{\kappa}_{2,2} := \hat{\mu}_{2,2} - |\hat{\mu}_{2,0}|^2$ of genuine planar $2$-reptiles and $3$-reptiles. A single entry in the Contractions column denotes the common value shared by all $k$ maps; where $\pm$ appears in both Contractions and Translations, top signs correspond to $j=1$ and bottom signs to $j=2$. Here $\omega := e^{2\pi i/3}$. The isosceles right triangle admits both an orientation-preserving $(+,+)$ representation (listed below) and a reflected $(-,-)$ representation with contractions $(1 \pm i)/2$ and translations $\pm 1$. Entries marked with $\dagger$ exhibit substantial self-overlap (their sub-pieces are not essentially disjoint; e.g., $1 \equiv \omega \pmod{1-\omega}$ in the asymmetric Eisenstein IFS), so their listed moments refer to the unique Hutchinson invariant probability measure~\eqref{eq:nu_def} rather than uniform Lebesgue measure.}\label{tab:canonical_moments}
\medskip
\footnotesize
\setlength{\tabcolsep}{3.1pt}
\renewcommand{\arraystretch}{1.5}
\begin{tabular}{@{}cllllccccc@{}}
\toprule
$k$ & Reptile Name & Contractions & Signs & Translations & $\hat{\mu}_{2,0}$ & $|\hat{\mu}_{2,1}|$ & $|\hat{\mu}_{3,0}|$ & $\hat{\mu}_{2,2}$ & $\hat{\kappa}_{2,2}$ \\
\midrule
$2$ & $1:\sqrt{2}$ Rectangle & $\frac{1}{i\sqrt{2}}$ & $(+,+)$ & $\pm 1$ & $\frac{1}{3}$ & $0$ & $0$ & $\frac{13}{9}$ & $\frac{4}{3}$ \\
$2$ & Tame Twindragon & $\frac{2}{1+i\sqrt{7}}$ & $(+,+)$ & $\pm 1$ & $\frac{1}{2\sqrt{2}}$ & $0$ & $0$ & $\frac{35}{24}$ & $\frac{4}{3}$ \\
$2$ & Asym.\ Tame Dragon$^\dagger$ & $\frac{\pm 1+i\sqrt{7}}{4}$ & $(+,+)$ & $\pm 1$ & $\frac{4}{11}$ & $\frac{2\sqrt{14}}{\sqrt{8591}}$ & $\frac{12\sqrt{14}}{\sqrt{31823}}$ & $\frac{3451}{2343}$ & $\frac{34553}{25773}$ \\
$2$ & Twindragon & $\frac{1}{1+i}$ & $(+,+)$ & $\pm 1$ & $\frac{1}{\sqrt{5}}$ & $0$ & $0$ & $\frac{23}{15}$ & $\frac{4}{3}$ \\
$2$ & Heighway Dragon & $\frac{\pm 1+i}{2}$ & $(+,+)$ & $\pm 1$ & $\frac{1}{2}$ & $\frac{1}{\sqrt{34}}$ & $\frac{3}{\sqrt{34}}$ & $\frac{83}{51}$ & $\frac{281}{204}$ \\
$2$ & Isosceles Right Tri. & $\frac{-1\mp i}{2}$ & $(+,+)$ & $\pm 1$ & $\frac{1}{2}$ & $\frac{1}{5\sqrt{2}}$ & $\frac{1}{\sqrt{2}}$ & $\frac{9}{5}$ & $\frac{31}{20}$ \\
$2$ & Parallelogram $P(\theta_0)$ & $\frac{e^{i\theta_0}}{\sqrt{2}}$ & $(-,-)$ & $\pm 1$ & $\frac{1}{2}$ & $0$ & $0$ & $\frac{19}{12}$ & $\frac{4}{3}$ \\
\midrule
$3$ & Asym.\ Eisenstein$^\dagger$ & $\frac{i}{\sqrt{3}},\, \frac{i}{\sqrt{3}},\, \frac{-\sqrt{3}+i}{2\sqrt{3}}$ & $(+,+,+)$ & $0, 1, \omega$ & $\frac{14\sqrt{39}}{31\sqrt{37}}$ & $\frac{108\sqrt{367}}{31\sqrt{317719}}$ & $\frac{162\sqrt{669}}{31\sqrt{69967}}$ & $\frac{63924475}{39397156}$ & $\frac{55454923}{39397156}$ \\
$3$ & $1:\sqrt{3}$ Rectangle & $\frac{1}{i\sqrt{3}}$ & $(+,+,+)$ & $-1, 0, 1$ & $\frac{1}{2}$ & $0$ & $0$ & $\frac{3}{2}$ & $\frac{5}{4}$ \\
$3$ & $\Z[\frac{1+i\sqrt{11}}{2}]$ Lattice Tile & $\frac{2}{1-i\sqrt{11}}$ & $(+,+,+)$ & $-1, 0, 1$ & $\frac{2}{\sqrt{15}}$ & $0$ & $0$ & $\frac{91}{60}$ & $\frac{5}{4}$ \\
$3$ & $\Z[1+i\sqrt{2}]$ Lattice Tile & $\frac{1}{1-i\sqrt{2}}$ & $(+,+,+)$ & $-1, 0, 1$ & $\frac{1}{\sqrt{3}}$ & $0$ & $0$ & $\frac{19}{12}$ & $\frac{5}{4}$ \\
$3$ & $30^\circ\text{--}60^\circ\text{--}90^\circ$ Tri. & $\frac{i}{\sqrt{3}},\, \frac{\mp(\sqrt{3}-i)}{2\sqrt{3}}$ & $(-,+,-)$ & $0, \frac{\sqrt{3}+i}{2}, \frac{\sqrt{3}+i}{2}$ & $\frac{\sqrt{7}}{4}$ & $\frac{\sqrt{19}}{10\sqrt{2}}$ & $\frac{\sqrt{91}}{10\sqrt{2}}$ & $\frac{39}{20}$ & $\frac{121}{80}$ \\
$3$ & Eisenstein $3$-Dragon & $\frac{2}{3+i\sqrt{3}}$ & $(+,+,+)$ & $-1, 0, 1$ & $\frac{2}{\sqrt{7}}$ & $0$ & $0$ & $\frac{51}{28}$ & $\frac{5}{4}$ \\
\bottomrule
\end{tabular}
\end{table}

\begin{figure}[p]
\centering
\includegraphics[width=\textwidth]{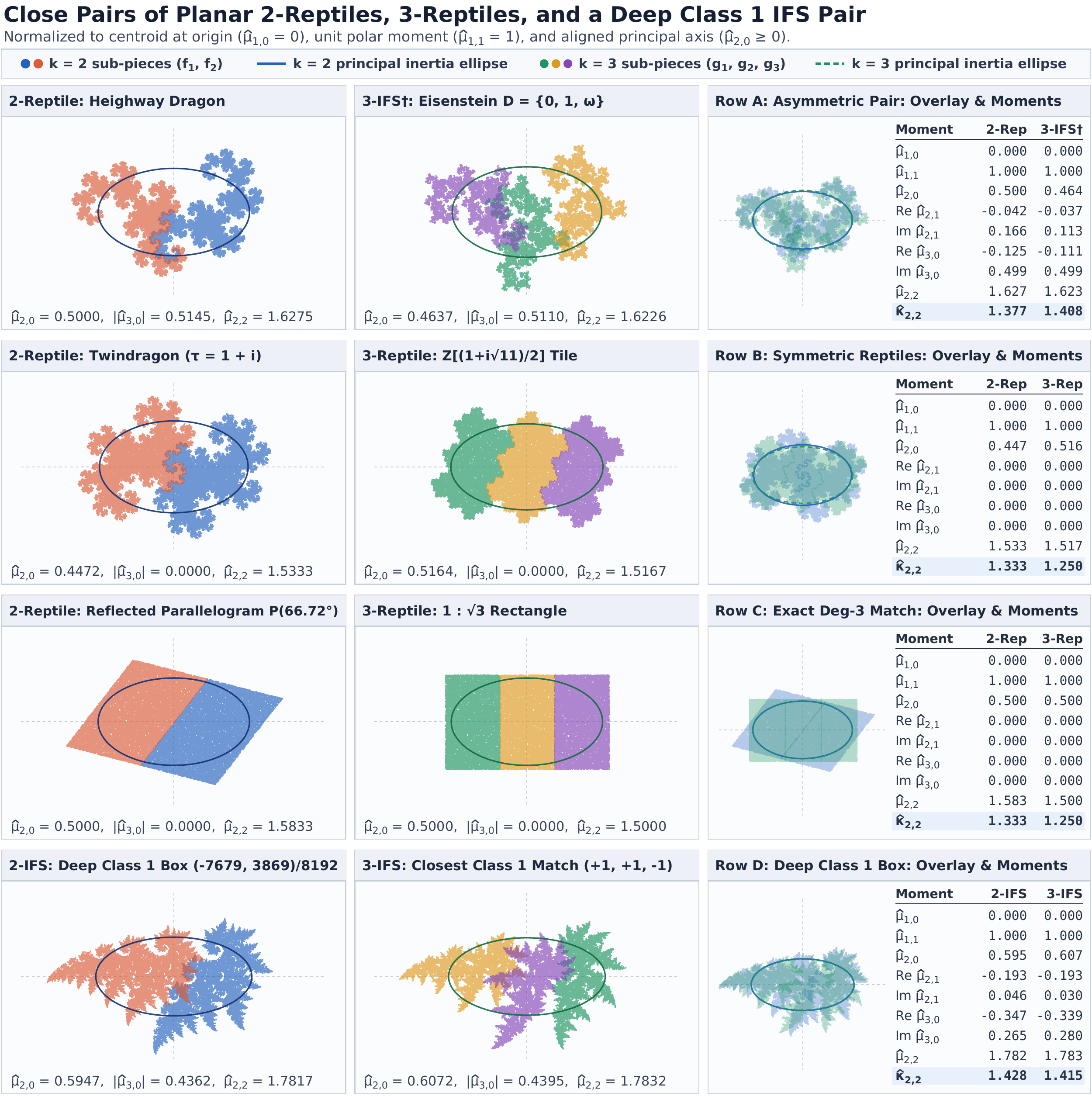}
\caption{Three close fractal/polygonal IFS pairs (Rows~A--C) alongside a near-miss IFS pair from one of the deepest Class~1 spatial boxes in our certificate tree (Row~D), showing the $k=2$ attractor (left column), the $k=3$ attractor (middle column), and their canonical overlay, principal inertia ellipses, and moment comparison table (right column). Row~A compares the asymmetric Heighway Dragon ($k=2$, non-overlapping) and the overlapping Eisenstein $3$-IFS $D=\{0,1,\omega\}$ ($k=3$, where $\omega \equiv 1 \pmod{1-\omega}$); Row~B compares the centrally symmetric Twindragon ($k=2$) and the $\Z[\frac{1+i\sqrt{11}}{2}]$ lattice $3$-reptile ($k=3$); Row~C compares the reflected $1:\sqrt{2}$ parallelogram $P(66.72^\circ)$ ($k=2$) and the $1:\sqrt{3}$ rectangle ($k=3$), which share \emph{identical} moments up to degree $3$ and separate at degree $4$ by $\Delta\hat{\kappa}_{2,2} = 1/12$; Row~D compares the $2$-IFS at the depth-$13$ Class~1 box $(-7679, 3869)/8192$ (\texttt{CertShard1\_1511.lean}) and its closest degree-$4$ matching Class~1 $3$-IFS ($\delta_3 = (+1,+1,-1)$), whose overlapping self-similar attractors match to Euclidean distance $0.0269$ across the displayed canonical moments.}\label{fig:close_reptiles}
\end{figure}

\begin{figure}[p]
\centering
\includegraphics[width=0.90\textwidth]{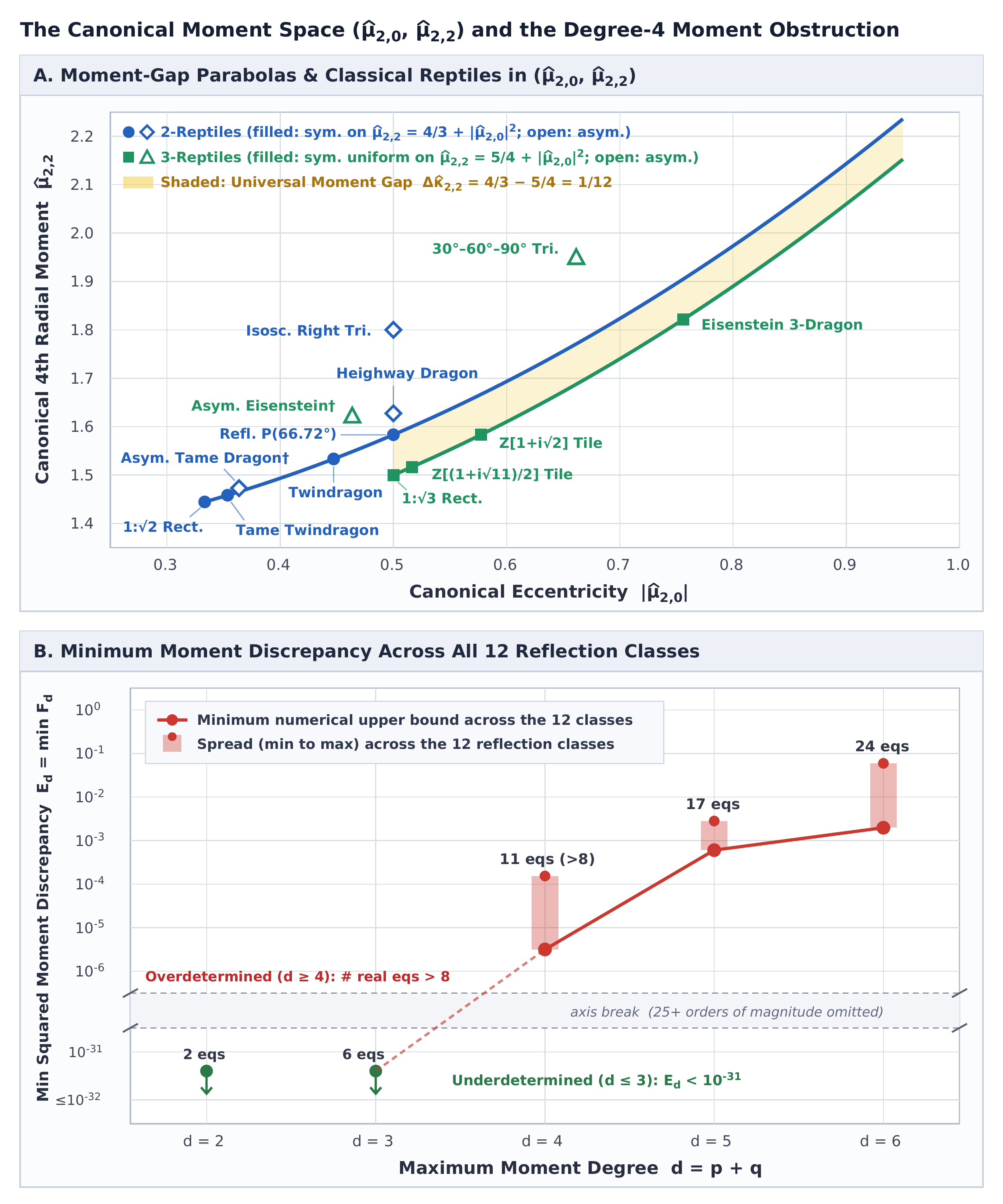}
\caption{Top (Panel~A): The canonical $(\hat{\mu}_{2,0}, \hat{\mu}_{2,2})$ moment space showing all $13$ families from Table~\ref{tab:canonical_moments} (two overlapping asymmetric IFSs are marked with $\dagger$ in Table~\ref{tab:canonical_moments}) alongside the parallel fourth-moment parabolas $\hat{\mu}_{2,2} = \frac{4}{3} + |\hat{\mu}_{2,0}|^2$ (centrally symmetric $2$-reptiles, filled blue circles; asymmetric $2$-IFSs, open blue diamonds) and $\hat{\mu}_{2,2} = \frac{5}{4} + |\hat{\mu}_{2,0}|^2$ (centrally symmetric uniform $3$-reptiles, filled green squares; asymmetric $3$-IFSs, open green triangles), separated by the universal vertical gap $\Delta\hat{\kappa}_{2,2} = 1/12$. Bottom (Panel~B): Numerical upper bounds on the minimum squared moment discrepancy $E_d(\epsilon_2, \delta_3) = \min F_d$ across all $12$ reflection classes (Table~\ref{tab:reflection_classes}) as a function of maximum degree $d = p+q$, plotted on a broken logarithmic axis to contrast the underdetermined regime at $d \le 3$ ($E_d < 10^{-31}$) with the overdetermined regime at $d \ge 4$ ($E_d \ge 3.17 \times 10^{-6}$).}\label{fig:moment_space}
\end{figure}

Table~\ref{tab:canonical_moments} lists the exact canonical moments ($\hat{\mu}_{0,0} = 1$, $\hat{\mu}_{1,0} = 0$, $\hat{\mu}_{1,1} = 1$, $\hat{\mu}_{2,0} \ge 0$) of the classical planar $2$-reptiles, the reflected $1:\sqrt{2}$ parallelogram $P(\theta_0)$, the principal families of planar $3$-reptiles, and two overlapping asymmetric comparison IFSs (marked with $\dagger$); see also the non-overlapping, centrally symmetric Davis--Knuth terdragon ($k=3$, $c_1 = c_3 = \frac{1}{2} - \frac{i}{2\sqrt{3}}$, $c_2 = \frac{i}{\sqrt{3}}$, translations $0, c_1, c_1+c_2$, signs $(+,+,+)$), which has exact canonical moments $\hat{\mu}_{2,0} = \sqrt{3/7}$, $\hat{\mu}_{2,1} = \hat{\mu}_{3,0} = 0$, $\hat{\mu}_{2,2} = \frac{13}{7}$, and $\hat{\kappa}_{2,2} = \frac{10}{7} \approx 1.4286 > \frac{4}{3}$ (it lies outside Theorem~\ref{thm:no_symmetric_lattice} because its piece centroids are collinear with $|S_2| = 4$ and its rotations are non-uniform, $u_1 = u_3 \neq u_2$). Figure~\ref{fig:close_reptiles} illustrates three close pairs of classical IFSs (Rows~A--C) together with a near-miss IFS pair from the deepest Class~1 spatial box in our certificate tree (Row~D), and Figure~\ref{fig:moment_space} plots all $13$ families from Table~\ref{tab:canonical_moments} in the canonical $(\hat{\mu}_{2,0}, \hat{\mu}_{2,2})$ plane alongside the universal fourth-moment parabolas:
\begin{enumerate}
  \item \textbf{Asymmetric Fractal Pair (Figure~\ref{fig:close_reptiles}, Row A):} The \emph{Heighway Dragon} ($k=2$, $f_1(z) = \frac{1+i}{2}z + 1$, $f_2(z) = \frac{-1+i}{2}z - 1$) and the overlapping \emph{Asymmetric Eisenstein $3$-IFS} ($k=3$, digit set $D = \{0, 1, \omega\}$ in $\Z[\omega]$ with $\lambda = 1 - \omega$ and rotations $c_1 = c_2 = e^{i\pi/3}/\lambda$, $c_3 = e^{2i\pi/3}/\lambda$; note $\omega \equiv 1 \pmod{\lambda}$, so $g_2$ and $g_3$ overlap) have canonical moments
    \begin{align*}
      \text{Heighway ($k=2$):} &\quad \hat{\mu}_{2,0} = 0.5000, \quad \hat{\mu}_{2,1} = -0.0416 + 0.1664i, \\
        &\quad \hat{\mu}_{3,0} = -0.1248 + 0.4991i, \quad \hat{\mu}_{2,2} = 1.6275, \\
      \text{Eisenstein ($k=3$):} &\quad \hat{\mu}_{2,0} = 0.4637, \quad \hat{\mu}_{2,1} = -0.0368 + 0.1125i, \\
        &\quad \hat{\mu}_{3,0} = -0.1113 + 0.4987i, \quad \hat{\mu}_{2,2} = 1.6226,
    \end{align*}
    achieving a Euclidean distance of $0.0667$ across the four displayed canonical moments.
  \item \textbf{Centrally Symmetric Fractal Pair (Figure~\ref{fig:close_reptiles}, Row B):} The \emph{Twindragon} ($k=2$, $\tau = 1+i$) and the \emph{$\Z[\frac{1+i\sqrt{11}}{2}]$ Lattice $3$-Reptile} ($k=3$, $D = \{-1,0,1\}$) have identical degree-$1$ and degree-$3$ moments ($\hat{\mu}_{1,0} = \hat{\mu}_{2,1} = \hat{\mu}_{3,0} = 0$), nearly identical inertia ellipses ($\hat{\mu}_{2,0} = 1/\sqrt{5} \approx 0.4472$ vs.\ $2/\sqrt{15} \approx 0.5164$), and fourth radial moments within $1.1\%$ ($\hat{\mu}_{2,2} = 23/15 \approx 1.5333$ vs.\ $91/60 \approx 1.5167$).
  \item \textbf{Exact Degree-3 Matching Family with Reflections (Figure~\ref{fig:close_reptiles}, Row C):} Every reflected $1:\sqrt{2}$ reptile parallelogram $P(\theta)$ ($\epsilon_1 = \epsilon_2 = -1$, $a_1 = a_2 = \frac{1}{\sqrt{2}}e^{i\theta}$, $\theta \in (0, \pi/2]$) is centrally symmetric ($\hat{\mu}_{2,1} = \hat{\mu}_{3,0} = 0$) with canonical eccentricity $\hat{\mu}_{2,0}(P(\theta)) = \frac{1}{3}\sqrt{5 + 4\cos 2\theta} \in [1/3, 1]$, and every reflected $1:\sqrt{3}$ reptile parallelogram $Q(\phi)$ ($\delta_1 = \delta_2 = \delta_3 = -1$, $c_1 = c_2 = c_3 = \frac{1}{\sqrt{3}}e^{i\phi}$, $\phi \in (0, \pi/2]$) is centrally symmetric with $\hat{\mu}_{2,0}(Q(\phi)) = \frac{1}{4}\sqrt{10 + 6\cos 2\phi} \in [1/2, 1]$. Consequently, $P(\theta)$ and $Q(\phi)$ share \emph{identical} moments of all degrees $d \le 3$ along the continuous $1$-parameter curve $4\sqrt{5 + 4\cos 2\theta} = 3\sqrt{10 + 6\cos 2\phi}$ for $\theta \in (0, \theta_0]$ and $\phi \in (0, \pi/2]$. At the endpoint $\phi = \pi/2$ ($1:\sqrt{3}$ rectangle $Q(90^\circ)$) and $\theta_0 = \frac{1}{2}\arccos(-11/16) \approx 66.72^\circ$, both tiles have $\hat{\mu}_{2,0} = 1/2$ and $\hat{\mu}_{2,1} = \hat{\mu}_{3,0} = 0$, separating for the first time at degree $4$ by the exact gap $\hat{\mu}_{2,2}(P(\theta_0)) - \hat{\mu}_{2,2}(Q(90^\circ)) = \frac{19}{12} - \frac{3}{2} = \frac{1}{12}$.
  \item \textbf{Deep Class~1 Box Near-Miss IFS Pair (Figure~\ref{fig:close_reptiles}, Row D):} At the midpoint $(t_1, t_2) = (-7679/8192,\, 3869/8192)$ of one of the four deepest Class~1 dyadic leaf boxes ($N = 8192$, depth~$13$, Weierstrass chart pair $(1, 0)$ in~\eqref{eq:weierstrass_chart}, certified as a standard mode-$9$ leaf by theorem \texttt{h\_0} in the supplementary Lean~4 file \texttt{CertShard1\_1511.lean}), the orientation-preserving $2$-IFS ($\epsilon_2 = (+1, +1)$, $a_1 \approx 0.4667 + 0.5312i$, $a_2 \approx 0.7038 + 0.0685i$, $b_1 = 1$, $b_2 = -1$) and its closest degree-$4$ matching Class~1 $3$-IFS ($\delta_3 = (+1, +1, -1)$, $\arg(c_1, c_2, c_3) \approx (75.32^\circ, 7.54^\circ, 81.63^\circ)$, $d_1 \approx 1.3493 + 0.2529i$, $d_2 \approx -1.4366 - 0.0487i$, $d_3 \approx 0.0873 - 0.2042i$, achieving $F_4 \approx 4.10 \times 10^{-3}$ in the $\mu_{1,1} = 2$ normalization of Table~\ref{tab:reflection_classes}) have canonical moments ($\hat{\mu}_{1,1} = 1$)
    \begin{align*}
      \text{Deep Class~1 $2$-IFS:} &\quad \hat{\mu}_{2,0} = 0.5947, \quad \hat{\mu}_{2,1} = -0.1934 + 0.0463i, \\
        &\quad \hat{\mu}_{3,0} = -0.3467 + 0.2647i, \quad \hat{\mu}_{2,2} = 1.7817, \\
      \text{Closest Class~1 $3$-IFS:} &\quad \hat{\mu}_{2,0} = 0.6072, \quad \hat{\mu}_{2,1} = -0.1926 + 0.0297i, \\
        &\quad \hat{\mu}_{3,0} = -0.3389 + 0.2799i, \quad \hat{\mu}_{2,2} = 1.7832,
    \end{align*}
    with Euclidean distance $0.0269$ across the four displayed canonical moments ($0.0441$ across all $10$ non-trivial real canonical parameters through degree~$4$: $\hat{\mu}_{2,0} \in \R$, $\hat{\mu}_{2,1}, \hat{\mu}_{3,0} \in \C$, $\hat{\mu}_{2,2} \in \R$, and $\hat{\mu}_{3,1}, \hat{\mu}_{4,0} \in \C$). Unlike the non-overlapping tiles in Rows~B--C (and the Heighway dragon in Row~A), the self-similar pieces in Row~D overlap substantially, so each attractor carries its unique Hutchinson invariant probability measure~\eqref{eq:nu_def} rather than uniform Lebesgue measure (ruled out a fortiori by the proof of Theorem~\ref{thm:general_obstruction}). While this degree-$4$ near-miss diverges at degree~$6$ ($F_6 \approx 3.60$), a second Class~1 $3$-IFS configuration at the same $(a_1, a_2)$---with $\arg(c_1, c_2, c_3) \approx (191.15^\circ, 10.55^\circ, 30.81^\circ)$ and $(d_1, d_2, d_3) \approx (0.5835 - 0.6294i,\, -1.4488 - 0.0151i,\, 0.8654 + 0.6444i)$---achieves $F_6 \approx 0.1718$; in the additively decoupled Putinar SOS relaxation, multiple near-active piece minima on $\Omega$ compete simultaneously until the spatial box width shrinks to $2/8192$.
\end{enumerate}

\clearpage
\section{Formal Verification in Lean 4}\label{sec:lean}

We have formalized the entire proof---from the topological and Lebesgue measure-theoretic definition of planar $k$-reptiles (definition \texttt{IsPlanarReptile} in the supplementary Lean~4 file \texttt{NoPlanarReptile.lean}), through the complex moment algebra and $(S_2, S_3, T)$ syzygies, to the exact integer stereographic--Bernstein--Putinar SOS certificates~\cite{Garloff1986,Putinar1993} (defined in Section~\ref{sec:obstruction}) across all $12$ canonical reflection classes---in Lean~4~\cite{deMouraUllrich2021} with Mathlib~\cite{Mathlib2020} (in the tradition of formal proof developments such as Harrison~\cite{Harrison2007} and Hales et al.~\cite{Hales2017}), culminating in the unconditional top-level theorem (in \texttt{NoPlanarReptile.lean})
\begin{quote}
\texttt{theorem NoPlanarReptile.no\_planar\_2\_reptile\_is\_3\_reptile (K : Set $\C$) :}\\
\hspace*{2em}\texttt{IsPlanarReptile 2 K $\to$ $\neg$\,IsPlanarReptile 3 K}
\end{quote}
with \textbf{zero \texttt{sorry}s, zero \texttt{native\_decide}, and zero custom axioms}. Four architectural choices make end-to-end kernel verification at this scale tractable:
\begin{enumerate}
  \item \textbf{Polynomial Orientation Conjugation:} Defining $\operatorname{oc}(\epsilon, z) := (\RePt z, \epsilon\,\ImPt z)$ for $\epsilon \in \R$ satisfying $\epsilon^2 = 1$ avoids branching into $2^5 = 32$ boolean cases; every reflection invariance lemma (such as $|\operatorname{oc}(\epsilon, z)|^2 = |z|^2$ and $\operatorname{oc}(\epsilon, zw) = \operatorname{oc}(\epsilon, z)\operatorname{oc}(\epsilon, w)$) is discharged in a single line by Mathlib's \texttt{linear\_combination} tactic with hypothesis $\epsilon^2 = 1$.
  \item \textbf{Homogenization of $3$-IFS Syzygies:} Replacing $4$ with $N = |d_1|^2 + |d_2|^2 + |d_3|^2$ where $d_3 = -(d_1 + d_2)$ turns every identity in Theorem~\ref{thm:3ifs_syzygies} into a homogeneous polynomial identity in four real variables $(\RePt d_1, \ImPt d_1, \RePt d_2, \ImPt d_2)$, verified in a single step by Lean's \texttt{ring} tactic before substituting $N = 4$.
  \item \textbf{Square-Root-Free Similarity Normalization and Measure Bridge:} Using Lebesgue--Haar Jacobian scaling for planar similarities in Mathlib, we prove that normalized two-dimensional Lebesgue measure $\nu = \Area(K)^{-1}\mathrm{Leb}|_K$ satisfies~\eqref{eq:nu_def} on any compact tile $K$ with non-empty interior, deduce $\mu_{1,1} > 0$ and distinctness of the $2$-IFS fixed points via open-set positivity, normalize $b_1 = 1$, $b_2 = -1$ algebraically without square roots, and reduce all $32$ sign tuples in $\{\pm 1\}^2 \times \{\pm 1\}^3$ to the $12$ canonical classes.
  \item \textbf{Mathlib-Free Kernel Certificate Architecture (\texttt{decide +kernel}):} Separating analytic soundness from finite integer certificate checking allows every certificate subshard file to depend \emph{only} on Lean~4's core \texttt{Init} library and lightweight integer verifier files (\texttt{CertDefs.lean}, \texttt{CertDecode.lean}, \texttt{CertFast.lean}, and \texttt{CertFast1.lean}). Every leaf theorem is checked directly inside Lean's trusted kernel via \texttt{by decide +kernel} over exact integers scaled by $S = 2^{24}$.
\end{enumerate}

The Lean~4 formalization in the supplementary materials is organized into the following files (with key Lean definitions in typewriter font):
\begin{itemize}
  \item \texttt{CertDefs.lean}, \texttt{CertDecode.lean}, \texttt{CertFast.lean}: Symmetry-chamber box pruning ($\ImPt(a_1) \ge 0$, plus $|\ImPt(a_2)| \le \ImPt(a_1)$ when $\epsilon_1 = \epsilon_2$, via \texttt{checkPrunedSym}), fixed-point rational/polynomial enclosures (\texttt{computeChartA}, \texttt{poly2ToQuad2}, \texttt{computeBoxQuadMoments}), $9$-point Bernstein control moments (\texttt{bernsteinControlMoments}) as well as $4$-corner affine control moments with shifted diagonal remainder (\texttt{extractMidAndDeltas}, \texttt{cornerMoments}, \texttt{checkLeaf}), and integer Cholesky Putinar SOS lower bounds (\texttt{sosLb}) in \texttt{CertDefs.lean}; compact hex-zigzag decoders (\texttt{s28}, \texttt{s36}) in \texttt{CertDecode.lean}; and strict call-by-value kernel evaluators (\texttt{checkLeafFast}) in \texttt{CertFast.lean}.
  \item \texttt{CertFast1.lean}, \texttt{CertClass1.lean}: Extended $4$-quadrant Putinar SOS verifier definitions (\texttt{sq28}, \texttt{sq36}, \texttt{sosLbQuad}, \texttt{checkChartTree1}) in \texttt{CertFast1.lean}---assigning each sign quadrant $\Omega_{s_x, s_y} = \Omega \cap \{s_x x_{c_3} \ge 0,\, s_y y_{c_3} \ge 0\}$ ($s_x, s_y \in \{\pm 1\}$) of the lone reflected piece $c_3$ its own dual vector $g_{s_x, s_y} \in \Z^{29}$ (\texttt{QuadSubLeaf.g}), re-certifying both $P_+$ on $\Omega$ and $P_-$ on $\Omega_{s_x, s_y}$ for each $g_{s_x, s_y}$ with additional Putinar multipliers $27 s_x x_{c_3}\|L_x^\top v_1(z)\|_2^2 + 27 s_y y_{c_3}\|L_y^\top v_1(z)\|_2^2$---together with the analytic soundness proof (\texttt{sosLbQuad\_sound}) and \texttt{no\_shared\_2\_3\_ifs\_expectation\_all} in \texttt{CertClass1.lean} (where \texttt{SharedIFSExp} quantifies over all real polynomials \texttt{IsPoly2} for convenience, evaluated only on monomials of degree at most~$6$).
  \item \texttt{CertPoly.lean}, \texttt{CertSoundness.lean}: Real polynomial evaluation semantics and end-to-end soundness proofs connecting integer Weierstrass enclosures, Chebyshev/Bernstein bounds, and Putinar SOS certificates to exact real moment contradiction across $\mathbb{T}^2 \times \Omega^3$.
  \item \texttt{CertShard0.lean}--\texttt{CertShard11.lean} (and $9{,}895$ parallel subshard files \texttt{CertShard$c$\_$i$.lean}): Kernel-verified spatial quadtree certificates covering all $12$ canonical reflection classes (Table~\ref{tab:lean_certs}). Each standard mode-$m$ leaf ($m \in \{1, 4, 9\}$) requires $m$ SOS decompositions when all $\delta_j$ share a common sign ($1$ piece polynomial $P_+$ or $P_-$, in Classes~$0, 3, 4, 7, 8, 11$) and $2m$ SOS decompositions when $\delta_3$ has mixed signs ($2$ piece polynomials $P_+$ and $P_-$, in Classes~$1, 2, 5, 6, 9, 10$). In Class~$0$, $5{,}072$ leaves use mode~$9$ and $18$ use mode~$4$ ($5{,}072 \times 9 + 18 \times 4 = 45{,}720$); all other standard leaves across Classes~$1$--$11$ use mode~$9$. In Class~$1$, $4{,}026$ leaves are standard mode-$9$ leaves ($18$ SOS blocks each) and $2{,}087$ leaves are $4$-quadrant $c_3$-split leaves (\texttt{BoxTree1.quadLeaf} in \texttt{CertFast1.lean}, $4 \times 9 \times 2 = 72$ SOS blocks each, totaling $4{,}026 \times 18 + 2{,}087 \times 72 = 222{,}732$).
  \item \texttt{NoPlanarReptile.lean}: Complex moment algebra, Theorems~\ref{thm:2ifs_universal}--\ref{thm:no_classical_symmetric} (note that the standalone helper theorem \texttt{no\_classical\_symmetric\_2\_reptile\_is\_any\_3\_reptile} accepts $9\RePt(V_{\bar{d}^2}) = -(16 - |S_2|^2)$ as an explicit hypothesis; the master theorem does not depend on it), the Lebesgue measure bridge from the predicate definition \texttt{IsPlanarReptile}, and the top-level non-existence theorem \texttt{no\_planar\_2\_reptile\_is\_3\_reptile} closing all $12$ classes.
\end{itemize}

\begin{table}[htbp]
\centering
\caption{Summary of the exact integer stereographic--Bernstein--Putinar SOS certificates verified in Lean~4 (\texttt{by decide +kernel}) across all $12$ canonical reflection classes $(\epsilon_2, \delta_3)$.}\label{tab:lean_certs}
\medskip
\footnotesize
\setlength{\tabcolsep}{4.5pt}
\begin{tabular}{@{}rllrrrrl@{}}
\toprule
Class & $2$-IFS $\epsilon_2$ & $3$-IFS $\delta_3$ & Leaves & SOS Certs & Max Depth & Subshards & Master Lean File \\
\midrule
$0$  & $(+1, +1)$ & $(+1, +1, +1)$ & $5{,}090$ & $45{,}720$  & $11$ ($N=2048$) & $438$   & \texttt{CertShard0.lean} \\
$1$  & $(+1, +1)$ & $(+1, +1, -1)$ & $6{,}113$ & $222{,}732$ & $13$ ($N=8192$) & $3{,}363$ & \texttt{CertShard1.lean} \\
$2$  & $(+1, +1)$ & $(+1, -1, -1)$ & $2{,}778$ & $50{,}004$  & $8$ ($N=256$)   & $806$   & \texttt{CertShard2.lean} \\
$3$  & $(+1, +1)$ & $(-1, -1, -1)$ & $1{,}507$ & $13{,}563$  & $6$ ($N=64$)    & $191$   & \texttt{CertShard3.lean} \\
\midrule
$4$  & $(+1, -1)$ & $(+1, +1, +1)$ & $3{,}024$ & $27{,}216$  & $7$ ($N=128$)   & $384$   & \texttt{CertShard4.lean} \\
$5$  & $(+1, -1)$ & $(+1, +1, -1)$ & $4{,}533$ & $81{,}594$  & $8$ ($N=256$)   & $1{,}241$ & \texttt{CertShard5.lean} \\
$6$  & $(+1, -1)$ & $(+1, -1, -1)$ & $4{,}500$ & $81{,}000$  & $8$ ($N=256$)   & $1{,}233$ & \texttt{CertShard6.lean} \\
$7$  & $(+1, -1)$ & $(-1, -1, -1)$ & $2{,}822$ & $25{,}398$  & $7$ ($N=128$)   & $363$   & \texttt{CertShard7.lean} \\
\midrule
$8$  & $(-1, -1)$ & $(+1, +1, +1)$ & $1{,}365$ & $12{,}285$  & $7$ ($N=128$)   & $177$   & \texttt{CertShard8.lean} \\
$9$  & $(-1, -1)$ & $(+1, +1, -1)$ & $2{,}449$ & $44{,}082$  & $9$ ($N=512$)   & $700$   & \texttt{CertShard9.lean} \\
$10$ & $(-1, -1)$ & $(+1, -1, -1)$ & $2{,}706$ & $48{,}708$  & $8$ ($N=256$)   & $769$   & \texttt{CertShard10.lean} \\
$11$ & $(-1, -1)$ & $(-1, -1, -1)$ & $1{,}784$ & $16{,}056$  & $6$ ($N=64$)    & $230$   & \texttt{CertShard11.lean} \\
\midrule
\multicolumn{3}{@{}l}{\textbf{Total / Max ($12$ Classes)}} & $\mathbf{38{,}671}$ & $\mathbf{668{,}358}$ & $\mathbf{13}$ ($N=8192$) & $\mathbf{9{,}895}$ & $12$ master shards \\
\bottomrule
\end{tabular}
\end{table}

\section{Concluding Remarks and Open Problems}\label{sec:conclusion}

The complex-moment and Putinar SOS methodology developed here resolves Gr\"unbaum's $(2, 3)$-reptile question in $\R^2$ without rationality or orientation restrictions, and suggests several natural directions for further investigation:
\begin{enumerate}
  \item \textbf{Degree-4 Sufficiency:} Table~\ref{tab:reflection_classes} provides strong numerical evidence that the $11$ real canonical moment equations through degree $d = 4$ already have no common root on $\mathbb{T}^2 \times \mathbb{T}^3 \times S^3$ across all $12$ reflection classes ($\min F_4 \approx 3.17 \times 10^{-6}$). While degrees $d \le 6$ make the single-piece Lagrangian relaxation tractable without coupling the three $3$-IFS pieces $(c_1, d_1), (c_2, d_2), (c_3, d_3)$ beyond $\sum d_j = 0$, $\sum |d_j|^2 = 4$, and $\sum (|d_j|^2 - 2)d_j^2 = 0$, a purely degree-$4$ proof coupling the three pieces via the syzygies~\eqref{eq:real_syzygy}--\eqref{eq:complex_syzygy} remains an interesting algebraic challenge.
  \item \textbf{General $(m, n)$-Reptiles in $\R^2$:} Every planar $k$-reptile is a $k^a$-reptile for all integers $a \ge 1$, and many elementary tiles also admit $p \times p$ grid subdivisions ($p \ge 2$): every triangle and parallelogram (as well as non-convex polyforms such as Golomb's sphinx hexiamond) is a $p^2$-reptile for every integer $p \ge 2$, so $[0, 1]^2$ is simultaneously a $4$-reptile and a $9$-reptile even though $4^a \neq 9^b$ for all positive integers $a, b$. More generally, writing $m = d_m u^2$ and $n = d_n v^2$ with $d_m, d_n \ge 1$ square-free, there exists a planar figure $K \subset \R^2$ that is simultaneously an $m$-reptile and an $n$-reptile whenever at least one of $m$, $n$, or $mn$ is a perfect square (equivalently, $d_m = 1$, $d_n = 1$, or $d_m = d_n$): if $d_m = d_n = 1$, then $[0, 1]^2$ suffices; if $d := \max(d_m, d_n) \ge 2$, then slicing the long side of the rectangle $[0, 1] \times [0, \sqrt{d}]$ into $d$ strips of width $1/\sqrt{d}$ (rotated by $90^\circ$) shows that it is both a $d$-reptile and a $w^2$-reptile for every $w \ge 2$, hence a $k$-reptile for every $k \in \{w^2, d w^2 : w \ge 1,\, k \ge 2\}$ (for instance, $[0, 1] \times [0, \sqrt{2}]$ and the isosceles right triangle are $(2, 9)$- and $(2, 18)$-reptiles, while $[0, 1] \times [0, \sqrt{3}]$ and the $30^\circ\text{--}60^\circ\text{--}90^\circ$ triangle are $(3, 4)$- and $(3, 12)$-reptiles). Note that existential quantification over $K$ is essential, since for a fixed tile even $m^a = n^b$ need not imply both subdivisions exist (an equilateral triangle is a $4$-reptile with $4^1 = 2^2$, yet is not a $2$-reptile). Conversely, it is natural to conjecture that \emph{there exists} a planar figure $K \subset \R^2$ that is simultaneously an $m$-reptile and an $n$-reptile ($m, n \ge 2$) \emph{if and only if} at least one of $m$, $n$, or $mn$ is a perfect square---excluding all pairs with distinct non-trivial square-free parts such as $(2, 3)$ (proved here), $(2, 5)$, $(2, 6)$, and $(3, 5)$---while the stronger multiplicative-dependence condition $m^a = n^b$ ($\log m / \log n \in \Q$) could only be expected for tiles $K$ admitting no $p^2$-grid subdivision. Notice also why the distinct degree-$4$ radial scaling factors $1 - m^{-2} \neq 1 - n^{-2}$ do not by themselves rule out pairs such as $(4, 9)$ or $(2, 9)$: whereas for $k = 3$ the quartic translation sum $\sum_{j=1}^3 |d_j|^4$ is uniquely fixed by $\sum d_j = 0$ and $\sum |d_j|^2 = 4$ (Theorem~\ref{thm:3ifs_syzygies}(1)), for $k \ge 4$ the additional freedom in $\sum_{j=1}^k |d_j|^4$ (alongside the linear growth of free IFS parameters with $m + n$) can absorb the radial scaling difference.
  \item \textbf{Higher-Dimensional Reptiles in $\R^D$ ($D \ge 3$):} In $\R^D$, a $k$-reptile has linear contraction factor $r_k = k^{-1/D}$, so the $O(D)$-invariant radial moments $\int_K \|x\|^{2s}\,d\nu$ scale at leading order by $k^{-2s/D}$. As in $\R^2$, grid subdivisions preclude an unrestricted obstruction for all $m \neq n$: the unit $D$-cube $[0, 1]^D$ is a $p^D$-reptile for every integer $p \ge 2$ (hence simultaneously a $(2^D, 3^D)$-reptile), and more generally the box $\prod_{j=0}^{D-1} [0, d^{j/D}]$ ($d \ge 2$) is both a $d$-reptile (slicing its longest edge into $d$ pieces and cyclically permuting coordinates) and a $w^D$-reptile for every $w \ge 2$, hence simultaneously a $(d^a u^D, d^b v^D)$-reptile for all $a, b \ge 0$ and $u, v \ge 1$ ($d^a u^D, d^b v^D \ge 2$). Outside pairs linked by such $D$-th-power subdivisions---in particular for $(m, n) = (2, 3)$ in any dimension $D \ge 2$---the distinct leading-order scalings $k^{-2s/D}$ suggest analogous higher-moment obstructions. Note in particular that in $\R^4 = \R^2 \times \R^2$, the Cartesian product $K_2 \times K_3$ of a planar $2$-reptile $K_2$ and a planar $3$-reptile $K_3$ is \emph{not} a Euclidean $(2, 3)$-reptile: subdividing $K_2$ into two copies of $2^{-1/2}K_2$ yields pieces $(2^{-1/2}K_2) \times K_3$ that are only affinely equivalent to $K_2 \times K_3$ (scaled by $2^{-1/2}$ on the first $\R^2$ factor and by $1$ on the second, rather than uniformly by $2^{-1/4}$). While one can lift a planar $k$-reptile $X \subset \R^2$ to a genuine $k$-reptile $X \times k^{-1/4}X \subset \R^4$ via the $SO(4)$ factor swap $(x, y) \mapsto (y, x)$---analogous to lifting $[0,1] \subset \R^1$ to the $1:k^{-1/2}$ reptile rectangle in $\R^2$---this requires incompatible relative factor scales $2^{-1/4} \neq 3^{-1/4}$ (as well as a common planar tile $X$) for $k=2$ and $k=3$.
\end{enumerate}

\paragraph{Code and Data Availability.}
{\sloppy All Lean~4 formalization source files (the top-level file \texttt{NoPlanarReptile.lean} and the verifier and soundness modules listed in Section~\ref{sec:lean}), together with the build configuration, the C and Python certificate generators that deterministically produce the $12$ master shards \texttt{CertShard0.lean}--\texttt{CertShard11.lean} and $9{,}895$ subshard files, and the figure-generation scripts, are included in the supplementary materials.\par}

\paragraph{Acknowledgments.}
This research, including its Lean formalization and the writing of this paper, was carried out with the assistance of Google's Gemini 4 Argon model. We also thank Claude and Michael Kleber for their many useful comments on the manuscript.

\end{document}